\documentclass[12pt,a4paper]{article}
\usepackage{amsmath}
\usepackage{amssymb}
\usepackage{mathtools}
\usepackage{amsthm}
\usepackage{url}

\newcommand{\1}[1]{{\mathbf 1}{\{#1\}}}

\newcommand{\eps}{\varepsilon}
\newcommand{\Z}{{\mathbb Z}}
\newcommand{\N}{{\mathbb N}}
\newcommand{\R}{{\mathbb R}}
\newcommand{\TT}{{\mathbb T}}
\newcommand{\F}{{\mathcal F}}
\newcommand{\G}{{\mathcal G}}
\newcommand{\LL}{{\mathcal L}}

\newcommand{\HH}{{\mathcal H}}
\let\phi=\varphi

\newcommand{\IP}{{\mathbb P}}
\newcommand{\IE}{{\mathbb E}}

\newcommand{\s}{{\widehat S}}
\newcommand{\bX}{{\widetilde X}}

\allowdisplaybreaks

\newtheorem{theo}{Theorem}[section]
\newtheorem{lem}[theo]{Lemma}

\newtheorem{prop}[theo]{Proposition}
\newtheorem{cor}[theo]{Corollary}
\newtheorem{rem}[theo]{Remark}

\title{Future minima of transient processes:\\
a Lyapunov function approach}

\author{Serguei~Popov\thanks{Centro de Matem\'atica, University of
Porto, Portugal.
E-mail: \texttt{serguei.popov@fc.up.pt}}}

\begin{document}

\maketitle

%

\begin{abstract}
Let~$X$ be a stochastic process with values in~$\R_+$, in discrete
or continuous time, such that $X_t\to\infty$ a.s., and let
$M(t)=\inf_{s\geq t}X_s$ be its future minimum process.
We show that the lower envelope of~$M$ is described by an integral
test as soon as the return probabilities of~$X$ are given, up to
multiplicative constants, by a decreasing Lyapunov function which
varies slowly enough, and the running maximum of~$X$ grows
polynomially. 
We also obtain results on the upper envelope of~$M$, which,
by contrast, is sensitive to finer details of the time
parametrization of~$X$.
For instance, for the norm of
the planar Brownian motion conditioned on never hitting the unit
disk, $\limsup_{t\to\infty}M(t)/\sqrt{t\ln\ln\ln t}=\sqrt{2}$ a.s.;
this identifies the value of a constant whose existence was
established by Collin and Comets.
\end{abstract}

\section{Introduction and results}
\label{s_intro}
Let~$X$ be a stochastic process with values in~$\R_+$ such that
$X_t\to\infty$ a.s. A natural way to measure how strongly~$X$
is transient is to study its \emph{future minimum}
$M(t)=\inf_{s\geq t}X_s$. The process~$M$ is non-decreasing
and, by transience, $M(t)\to\infty$ a.s.; so, it is natural to ask
how fast it goes to infinity. Since~$M$ is random, the answer is
given in terms of its \emph{lower} and \emph{upper envelopes}, that
is, by determining which deterministic functions~$f$ are such that,
a.s., $M(t)\geq f(t)$ (respectively, $M(t)\leq f(t)$) for all large
enough~$t$.
The future minimum has been studied for several classes of
transient processes:
for transient Bessel processes and
random walks this is a classical subject, cf.\
e.g.~\cite{DE51,KLL94}. For the norm of the two-dimensional
Brownian motion conditioned on never hitting the unit disk, sharp
results on~$M$ were obtained in~\cite{CC22}, and the
two-dimensional conditioned simple random walk was considered
in~\cite{CP23,PRU20}. The purpose of this paper is to show that,
when the probabilities of return of~$X$ decay slowly (for
instance, logarithmically) in the level, the lower envelope
of~$M$ can be obtained using only these probabilities and very
rough bounds on the running maximum. We formulate this in the
language of Lyapunov functions~\cite{MPW16}, in a generality
that includes discrete time and non-Markovian processes:
a \emph{decreasing} Lyapunov function controls the returns of the
process, and an \emph{increasing} one controls the time; this is
the scheme used in Section~3.10 of~\cite{MPW16} (see~(3.51)--(3.52)
there) to obtain lower bounds on transient Lamperti processes.

Our results are of three kinds. First, if the probabilities of
return are known up to multiplicative constants and decay slowly
enough, then the lower envelope of~$M$ is described by an integral
test, and, for this, polynomial bounds on the running maximum
suffice (Theorems~\ref{t_space} and~\ref{t_time}; one-sided bounds
on the probabilities of return give one-sided results, see
Theorem~\ref{t_onesided}). Second, under a Gaussian bound on~$X$
and a bound on the conditional probability of escape in terms of
a non-decreasing function~$\LL$ (which can be obtained from
a Lyapunov function, see Lemma~\ref{l_Lyapunov_E}), we show that,
a.s., $M(t)=O\big(\sqrt{t\ln\LL(\sqrt{t})}\big)$
(Theorem~\ref{t_upper}), and give a criterion for the corresponding
lower bound (Theorem~\ref{t_lower_upper}). Third, if~$X$ is continuous
and~$\phi(X)$ is a local martingale for a decreasing
function~$\phi$, then, in the scale $\ln(1/\phi)$, the future
minimum indexed by the level has the same law as the future
minimum indexed by the level of the Brownian motion with
drift~$\frac{1}{2}$. This leads to an integral
test for the small values of the gap between the running maximum
and the future minimum (Theorem~\ref{t_cont}; cf.\ Adelman and
Shi~\cite{AS96} for Bessel processes), and, when the running
maximum is known precisely enough, to an integral test for the
upper envelope of~$M$ (Theorem~\ref{t_upper_cont}).

The examples of Section~\ref{s_examples} 
show that the upper
envelope of~$M$ is quite sensitive to the rate of decay of the
probabilities of return. Consider
the diffusions of Section~\ref{s_ex_diff}, whose drift involves~$n$
iterated logarithms and a parameter $a>1$, so that the probability
of ever returning to~$v$ from $y>v$ equals
$(\ln_nv/\ln_ny)^{a-1}$, where~$\ln_n$ is the $n$-fold iterated
logarithm (for $n=1$ and $a=2$,
this is the norm of the planar Brownian motion conditioned on never
hitting the unit disk~\cite{CC22}). If $n=1$, then, for every
$a>1$, $\limsup_{t\to\infty}M(t)/\sqrt{t\ln\ln\ln t}=\sqrt{2}$ a.s.;
for $a=2$, this identifies the constant of Theorem~1.2
of~\cite{CC22}. If $n=2$, then, for any $\eps,K>0$, a.s.,
$M(t)\leq\sqrt{t}\,e^{-(\ln t)^{1-\eps}}$ for all large enough~$t$,
but $M(t)\geq\sqrt{t}\,e^{-\ln t/(\ln\ln t)^K}$ for arbitrarily
large~$t$; that is, $\sqrt{t}/M(t)$ eventually exceeds any power
of~$\ln t$, but is of order $t^{o(1)}$ for arbitrarily large~$t$.
If $n\geq3$, then $\ln M(t)/\ln t\to0$ a.s., that is,
the future minimum is eventually smaller than any positive power
of~$t$ (Proposition~\ref{p_diffusion_upper}). For the discrete-time
counterparts of these diffusions, which include the conditioned
planar simple random walk, we obtain, for $n=1$, an upper bound of
the same order as for the diffusions (Propositions~\ref{p_Lamperti}
and~\ref{p_SRW}); for the conditioned walk, the above result for
$a=2$ together with the coupling of~\cite{CP23} shows that the
corresponding limsup equals~$1$ (Corollary~\ref{c_SRW}).

Let us now describe the setting.
Let~$\TT$ be either~$\Z_+$ or~$\R_+$, and let
$X=(X_t, t\in\TT)$ be a process with values in~$\R_+$, adapted
to a filtration $(\F_t, t\in\TT)$ (which satisfies the usual
conditions if $\TT=\R_+$); when $\TT=\R_+$, we always assume
that~$X$ has continuous trajectories. In Sections~1--5, we assume
that~$X$ is \emph{transient}, in the sense that
$X_t\to\infty$ a.s., as $t\to\infty$.
For $y\geq 0$ and $t\in\TT$ define
\begin{align*}
 \sigma_y &= \inf\{t\in\TT: X_t\geq y\}, &
 m(y) &= \inf_{s\geq \sigma_y} X_s,\\
 M(t) &= \inf_{s\geq t} X_s, &
 \bX_t &= \sup_{s\leq t} X_s,
\end{align*}
and, for $v<y$,
\[
 \tau_{y,v} = \inf\{t\geq \sigma_y : X_t\leq v\}.
\]
Thus, $M$ is the future minimum process, $m$ is
``the future minimum indexed by the level'', and, by transience,
$\{m(y)\leq v\}=\{\tau_{y,v}<\infty\}$.
Clearly, $m$ is non-decreasing, $m(y)\leq X_{\sigma_y}$, and,
since $\sigma_{\bX_t}\leq t<\sigma_y$ for $y>\bX_t$,
\begin{equation}
\label{sandwich}
 m(\bX_t) \leq M(t) \leq m(y)
 \quad \text{for all } y>\bX_t,
 \qquad \text{and} \qquad M(\sigma_y)=m(y).
\end{equation}
So, to study~$M$ one may first study~$m$ (which only requires
knowledge of the probabilities of return), and then use
some control on~$\bX$.

\subsection{Lower envelope}
\label{s_intro_lower}
Let $-\infty\leq x_*<\infty$ be such that a.s.\ $X_t\in(x_*,\infty)$
for all $t\in\TT$, and let~$\Phi$ be the class of continuous
strictly decreasing functions $\phi:(x_*,\infty)\to(0,\infty)$ such
that $\phi(x)\to 0$ as $x\to\infty$. For a positive function~$\psi$,
we denote
\[
  L_\psi(x) = \ln\frac{1}{\psi(x)};
\]
so, if $\phi\in\Phi$, then~$L_\phi$ is continuous, strictly
increasing, and $L_\phi(x)\to\infty$ as $x\to\infty$.
Our main assumption is the following:
\begin{itemize}
 \item[\textbf{(H)}] There exist $\phi\in\Phi$, $K\geq 1$, and
 $x_0>x_*$ such that, for all $x_0\leq v<y$,
\[
 K^{-1}\frac{\phi(X_{\sigma_y})}{\phi(v)}
  \leq \IP\big[m(y)\leq v \mid \F_{\sigma_y}\big]
  \leq K\frac{\phi(X_{\sigma_y})}{\phi(v)} \qquad \text{a.s.}
\]
\end{itemize}
In words, having reached~$[y,\infty)$, the process ever returns
to~$(x_*,v]$ with probability of order~$\phi(X_{\sigma_y})/\phi(v)$.
Whenever~(H) is assumed, $\phi$ denotes the function from~(H).
Note that only the values of~$\phi$ on~$[x_0,\infty)$ enter~(H),
and that~$\phi$ can be replaced in~(H) (with another~$K$) by any
$\tilde\phi\in\Phi$ such that $\phi/\tilde\phi$ is bounded
away from~$0$ and~$\infty$ on~$[x_0,\infty)$.
For a transient one-dimensional diffusion with scale
function~$s$ such that $s(\infty):=\lim_{x\to\infty}s(x)<\infty$,
(H) holds with $K=1$ for $\phi=s(\infty)-s$. In general, (H)
follows from the existence of suitable Lyapunov functions, see
Lemma~\ref{l_Lyapunov_H} below.
We also need to control the overshoot:
\begin{itemize}
 \item[\textbf{(O)}] There exists $\kappa\in(0,1]$ such
 that, a.s., $\phi(X_{\sigma_y})\geq \kappa\phi(y)$
 for all large enough~$y$.
\end{itemize}
When $\TT=\R_+$, (O) holds with $\kappa=1$, since the trajectories
of~$X$ are continuous and therefore $X_{\sigma_y}=y$ for $y>X_0$;
when $\TT=\Z_+$, it holds e.g.\ if the jumps of~$X$ are bounded
from above by a constant~$B$ and $\phi(y+B)\geq \kappa\phi(y)$
for all large~$y$.

To explain the form of the integral test below, note that, by~(H),
for $b>0$ such that $L_\phi(y)-b\geq L_\phi(x_0)$, the conditional
probability $\IP[L_\phi(y)-L_\phi(m(y))\geq b\mid\F_{\sigma_y}]$
lies between $K^{-1}e^{-b}\phi(X_{\sigma_y})/\phi(y)$ and
$Ke^{-b}\phi(X_{\sigma_y})/\phi(y)$, and that, under~(O), a.s.,
$\kappa\leq\phi(X_{\sigma_y})/\phi(y)\leq1$ for all large
enough~$y$. So, if $b=\ln\frac{1}{g(L_\phi(y))}$ satisfies the
above restrictions, then, for all large enough~$y$, this
conditional probability is of order~$g(L_\phi(y))$.

\begin{theo}
\label{t_space}
Assume~(H), and let $g:\R_+\to(0,\infty)$ be a non-increasing
function.
\begin{itemize}
 \item[(i)] If $\int^\infty g(u)\,du<\infty$, then, a.s.,
\[
 L_\phi(y)-L_\phi\big(m(y)\big) < \ln\frac{1}{g(L_\phi(y))}
 \quad \text{ for all large enough }y.
\]
 \item[(ii)] If $\int^\infty g(u)\,du=\infty$ and~(O) holds,
then there exists $\lambda>0$ (depending only on~$K$
and~$\kappa$) such that, with $y_k:=L_\phi^{-1}(\lambda k)$
(defined for all large enough~$k$), a.s.,
\[
 L_\phi(y_k)-L_\phi\big(m(y_k)\big) \geq \ln\frac{1}{g(L_\phi(y_k))}
 \quad \text{ for infinitely many }k.
\]
\end{itemize}
\end{theo}

To pass from~$m$ to~$M$, we need two more assumptions:
\begin{itemize}
 \item[\textbf{(LR)}] There exists $C$ such that
 $\phi(\sqrt{x})\leq C\phi(x)$ for all large enough~$x$.
 \item[\textbf{(P)}] There exist $0<\gamma_1\leq \gamma_2<\infty$ such
 that, a.s., $t^{\gamma_1}\leq \bX_t\leq t^{\gamma_2}$ for all
 large enough~$t$.
\end{itemize}
Iterating~(LR) and using the monotonicity of~$\phi$, we see that
$\phi(x^a)\asymp\phi(x)$ for every fixed $a>0$; in other words,
the function $u\mapsto\phi(e^u)$ is O-regularly varying,
see~\cite[Chapter~2]{BGT87}.\footnote{This is weaker than regular
variation of that function.} Condition~(LR) holds e.g.\ for
$\phi(x)=(\ln x)^{-\theta}$ or $\phi(x)=(\ln\ln x)^{-\theta}$,
$\theta>0$, but not for $\phi(x)=x^{-\theta}$.
Condition~(P) is usually easy to verify, see
Lemma~\ref{l_Lyapunov_P}.

\begin{theo}
\label{t_time}
Assume~(H), (LR), (P), and let $g:\R_+\to(0,\infty)$ be a
non-increasing function. Then the probability of the event
\[
 \Big\{L_\phi(t)-L_\phi\big(M(t)\big) \geq \ln\frac{1}{g(L_\phi(t))}
  \text{ for arbitrarily large }t\Big\}
\]
equals~$0$ if $\int^\infty g(u)\,du<\infty$, and equals~$1$ if
$\int^\infty g(u)\,du=\infty$.
\end{theo}

In the scale~$L_\phi$, the test of Theorem~\ref{t_time} measures how far
the future minimum lags behind~$t$. Note that the time~$t$ enters
here as an argument of~$L_\phi$: by~(LR) and~(P), we have
$L_\phi(\bX_t)=L_\phi(t)+O(1)$ (see~\eqref{phi_y_t} below), so that~$t$ plays
the role of the running maximum, and, since the test is insensitive
to bounded shifts of~$L_\phi$, it does not see the clock of the process.
Note also that~(O) is not assumed in Theorem~\ref{t_time}: it
follows from~(LR) and~(P), see~\eqref{O_from_P} below. Taking $g(u)=u^{-1}$ and then
$g(u)=u^{-1}(\ln u)^{-1-\eps}$
with arbitrarily small $\eps>0$, we obtain

\begin{cor}
\label{c_limsup}
Under the assumptions of Theorem~\ref{t_time}, a.s.,
\[
 \limsup_{t\to\infty} \frac{L_\phi(t)-L_\phi(M(t))}{\ln L_\phi(t)} = 1
 \qquad \text{and} \qquad
 \lim_{t\to\infty} \frac{L_\phi(M(t))}{L_\phi(t)} = 1.
\]
\end{cor}

In Theorem~\ref{t_time}, the time is controlled by~(P) alone;
the ``polynomial'' case $\phi(x)\asymp x^{-\theta}$, where~(LR)
fails, is discussed in Remark~\ref{r_polynomial}.

The upper bound in~(H) is usually obtained from a supermartingale,
and the lower bound from a submartingale (see
Lemma~\ref{l_Lyapunov_H}). To have the same function~$\phi$ on
both sides, these two Lyapunov functions must be comparable.
Sometimes, however, one can only construct a supermartingale and a
submartingale which are close to each other, but whose ratio is
unbounded (see Remark~\ref{r_Lamperti} below). For such
situations, we also consider the following one-sided versions
of~(H) (conditions~(O) and~(LR) for the functions~$\phi_\pm$ below
are understood with~$\phi_\pm$ in place of~$\phi$):
\begin{itemize}
 \item[\textbf{(H${}^+$)}] There exist $\phi_+\in\Phi$, $K\geq 1$,
 and $x_0>x_*$ such that, for all $x_0\leq v<y$,
\[
 \IP\big[m(y)\leq v \mid \F_{\sigma_y}\big]
  \leq K\frac{\phi_+(X_{\sigma_y})}{\phi_+(v)} \qquad \text{a.s.}
\]
 \item[\textbf{(H${}^-$)}] There exist $\phi_-\in\Phi$, $K\geq 1$,
 and $x_0>x_*$ such that, for all $x_0\leq v<y<z$,
\[
 \IP\big[\tau_{y,v}<\sigma_z \mid \F_{\sigma_y}\big]
  \geq \frac{K^{-1}\phi_-(X_{\sigma_y})-K\phi_-(z)}{\phi_-(v)}
  \qquad \text{a.s.}
\]
\end{itemize}
Clearly, (H) implies~(H${}^+$) with $\phi_+=\phi$. It also
implies~(H${}^-$) with $\phi_-=\phi$ and the same~$K$: since
$\{m(y)\leq v\}\subset\{\tau_{y,v}<\sigma_z\}\cup\{m(z)\leq v\}$,
it is enough to apply the lower bound in~(H) at~$\sigma_y$ and the
upper bound in~(H) at~$\sigma_z$, and to use that
$\phi(X_{\sigma_z})\leq\phi(z)$. Conversely, sending~$z$ to
infinity in~(H${}^-$), we see that (H${}^+$) and~(H${}^-$) with
$\phi_+=\phi_-=\phi$ imply~(H). So, Theorems~\ref{t_space}
and~\ref{t_time} and Corollary~\ref{c_limsup} are contained in the
following result.

\begin{theo}
\label{t_onesided}
\begin{itemize}
 \item[(i)] Assume~(H${}^+$). Then the convergent parts of
 Theorems~\ref{t_space} and~\ref{t_time} hold with~$\phi_+$ in
 place of~$\phi$ (for Theorem~\ref{t_time}, assuming also
 that~(P) holds and that~$\phi_+$ satisfies~(LR)). In the latter
 case, also, a.s.,
\[
 \limsup_{t\to\infty}
 \frac{L_{\phi_+}(t)-L_{\phi_+}(M(t))}{\ln L_{\phi_+}(t)} \leq 1
 \qquad \text{and} \qquad
 \lim_{t\to\infty} \frac{L_{\phi_+}(M(t))}{L_{\phi_+}(t)} = 1.
\]
 \item[(ii)] Assume~(H${}^-$). Then the divergent parts of
 Theorems~\ref{t_space} and~\ref{t_time} hold with~$\phi_-$ in
 place of~$\phi$ (for Theorem~\ref{t_space},
 assuming also
 that~$\phi_-$ satisfies~(O), and, for Theorem~\ref{t_time}, that~(P)
 holds and~$\phi_-$ satisfies~(LR)). In the latter case, also, a.s.,
\[
 \limsup_{t\to\infty}
 \frac{L_{\phi_-}(t)-L_{\phi_-}(M(t))}{\ln L_{\phi_-}(t)} \geq 1.
\]
\end{itemize}
\end{theo}

\subsection{Upper envelope}
\label{s_intro_upper}
Since $\{M(t)>v\}$ is the event that~$X$ does not visit~$(x_*,v]$
after time~$t$, both envelopes of~$M$ depend on the joint
behaviour of the probabilities of return and of the clock of the
process. However, in Theorem~\ref{t_time} the clock is controlled
by~(P) alone, and the test does not see it; for the upper envelope,
this is not the case: for instance, when $\TT=\R_+$, replacing~$X_t$
by~$X_{t^2}$ does not affect~(H) and~(P), but changes the upper
envelope of~$M$. We need the following two assumptions:
\begin{itemize}
 \item[\textbf{(E)}] There exist $B\geq0$ and $x_0>x_*+B$, and
 a non-decreasing function~$\LL$ on the interval~$[x_0-B,\infty)$
 such that $\LL(x)\to\infty$ as $x\to\infty$ and, for all $t\in\TT$
 and $v\geq x_0$,
\[
 \IP\big[M(t)>v\mid\F_t\big]\leq \LL(X_t)-\LL(v-B)
 \qquad \text{a.s.\ on }\{X_t>v\}.
\]
 \item[\textbf{(G)}] There exist $C_G>0$, $C_G^*\geq1$, and~$t_0$
 such that $\IP[X_t\geq x]\leq C_G^* e^{-C_Gx^2/t}$ for all
 $t\in\TT$, $t\geq t_0$, and all $x\geq0$.
\end{itemize}
In words, (E) says that, being at~$X_t>v$, the process never
returns to $(x_*,v]$ with probability at most
$\LL(X_t)-\LL(v-B)$, where~$B$ accounts for the undershoot.
Typically, $\LL=L_\psi$, where~$\psi$ is a decreasing function
such that~$\psi(X)$ is a submartingale up to the time of return
to~$(x_*,v]$, see Lemma~\ref{l_Lyapunov_E}; in particular, for
continuous processes such that~$\phi(X)$ is a local martingale,
(E) holds with $\LL=L_\phi$ and $B=0$. In general, (E) is an assumption
separate from~(H): the latter determines the probabilities of
return only up to the factor~$K$ (and only at the
times~$\sigma_y$), whereas~(E) requires the probability of escape
to be small when $\LL(X_t)-\LL(v-B)$ is small. In the examples of
Section~\ref{s_examples}, the functions~$\LL$ and~$L_\phi$ are of the
same order. Condition~(G) is a Gaussian
bound on the one-dimensional distributions of~$X$: it says
that~$X$ does not move faster than diffusively, and this is the
only information on the clock of the process that
Theorem~\ref{t_upper} uses. It can also be obtained by
means of a Lyapunov function, namely~$e^{\alpha x^2}$, see
Lemma~\ref{l_Gauss}.

\begin{theo}
\label{t_upper}
Assume~(E) and~(G). Then, a.s.,
\[
 \limsup_{t\to\infty}\frac{M(t)}{\sqrt{t\ln \LL(\sqrt{t})}}
 \leq\frac{1}{\sqrt{C_G}}.
\]
\end{theo}

For $\LL(x)=\theta\ln\ln x$ (which corresponds to
$\psi(x)=(\ln x)^{-\theta}$) the above bound is of order
$\sqrt{t\ln\ln\ln t}$. For the diffusions of
Section~\ref{s_ex_diff} with $n=1$, even the constant in
Theorem~\ref{t_upper} is sharp (Proposition~\ref{p_diffusion_upper};
the lower bound comes from the criterion of
Section~\ref{s_upper}). In general, however, Theorem~\ref{t_upper}
is not sharp, see Theorem~\ref{t_upper_cont} below.

\subsection{Continuous processes}
\label{s_intro_cont}
When $\TT=\R_+$ and $\phi(X)$ is a local martingale for some
$\phi\in\Phi$, the process~$m$ has a universal description.
For a Brownian motion with drift
$Y_r=y_0+W_r+\frac{r}{2}$, we denote by $\sigma^Y_u$ and
$m^Y(u)$, $u\in\R$, the above-defined quantities for the
process~$Y$.

\begin{theo}
\label{t_cont}
Assume that $\TT=\R_+$, $X_0=x_0$, and that
$\phi(X)$ is a (continuous) local martingale for some
$\phi\in\Phi$. Then, (H) holds with this~$\phi$, with $K=1$, and
with this~$x_0$, and
\begin{itemize}
 \item[(i)] there exists a standard Brownian motion~$W$ such that,
 with $Y_r=L_\phi(x_0)+W_r+\frac{r}{2}$,
\[
  L_\phi\big(m(y)\big) = m^Y\big(L_\phi(y)\big)
   \qquad \text{for all }y\geq x_0;
\]
 \item[(ii)] for any non-increasing function $h:\R_+\to(0,1)$,
 abbreviating $D_t = L_\phi(\bX_t)-L_\phi(M(t))$, we have
\[
 \IP\big[D_t \leq h\big(L_\phi(\bX_t)\big)
  \text{ for arbitrarily large }t\big]
  = \begin{cases}
     0, & \text{if } \int^\infty \frac{du}{\ln(1/h(u))}<\infty,\\[3pt]
     1, & \text{if } \int^\infty \frac{du}{\ln(1/h(u))}=\infty.
    \end{cases}
\]
\end{itemize}
\end{theo}

Note that $D_t = \ln\frac{\phi(M(t))}{\phi(\bX_t)}\geq 0$
measures the gap between the running maximum and the future
minimum. Taking $h(u)=\exp(-u\ln u)$ and then
$h(u)=\exp(-u\ln^{1+\eps}u)$ we obtain

\begin{cor}
\label{c_gap}
Under the assumptions of Theorem~\ref{t_cont}, a.s.,
\[
 \limsup_{t\to\infty}
 \frac{\ln\ln\frac{1}{D_t} - \ln L_\phi(\bX_t)}{\ln\ln L_\phi(\bX_t)} = 1
\]
(with the conventions $\ln\ln\frac{1}{D_t}=-\infty$ when
$D_t\geq 1$, and $\ln\ln\frac{1}{D_t}=+\infty$ when $D_t=0$).
\end{cor}

Theorem~\ref{t_cont} needs neither the Markov property nor any
control of the time: the law of the process $(m(y), y\geq x_0)$
is determined by~$\phi$. Moreover, $m$ does not change if~$X$ is
replaced by $(X_{T(s)}, s\geq0)$, where~$T$ is a (possibly random)
continuous non-decreasing map of~$\R_+$ onto~$\R_+$.

\begin{rem}
\label{r_Bessel}
For the Bessel process of dimension $d>2$ we have
$\phi(x)=x^{2-d}$ and $D_t=(d-2)\ln\frac{\bX_t}{M(t)}$.
The gap $\bX_t-M(t)$ between the past supremum and the future
infimum of a transient Bessel process was studied
in~\cite{AS96,Kho95,Shi95}; the integral test of~\cite{Shi95}
concerns its large values, and that of Adelman and
Shi~\cite{AS96} its small values. In the form stated
in~\cite[Theorem~H]{CFR09b}, the latter reads: if $\rho(t)>1$
is such that $\ln\rho(t)/\ln t$ is non-decreasing, then, a.s.,
$\bX_t-M(t)>1/\rho(t)$ for all large enough~$t$ if and only if
$\int^\infty\frac{dt}{t\ln\rho(t)}<\infty$. Theorem~\ref{t_cont}~(ii)
implies this test (if the Bessel process starts at~$0$, one applies
Theorem~\ref{t_cont} to the process after its first hitting time
of~$1$). Indeed, let $r(s)=\ln\rho(e^s)$, so that $r(s)/s$
is positive and non-decreasing, and
$\int^\infty\frac{dt}{t\ln\rho(t)}=\int^\infty\frac{ds}{r(s)}$.
Since $\bX_t-M(t)=\bX_t\big(1-e^{-D_t/(d-2)}\big)$ and
$\ln\bX_t=(\frac{1}{2}+o(1))\ln t$ a.s., for all large enough~$t$
the event $\{\bX_t-M(t)\leq1/\rho(t)\}$ contains, and is contained
in, events of the form $\{D_t\leq h(L_\phi(\bX_t))\}$, where
$\ln\frac{1}{h(u)}=\frac{u}{d-2}+r(u/c)+O(1)$ and $c>0$ is a
constant (different for the two events); since $r(s)/s$ is positive
and non-decreasing, $\int^\infty\frac{du}{\ln(1/h(u))}<\infty$ if
and only if $\int^\infty\frac{ds}{r(s)}<\infty$. Note, however, that
in Theorem~\ref{t_cont}~(ii) the gap is indexed by the level
$L_\phi(\bX_t)$ rather than by the time, and that only the
monotonicity of~$h$ is required.
\end{rem}

\begin{rem}
\label{r_cont}
The proof of Theorem~\ref{t_cont}~(ii) is based on the fact
that, for the process~$Y$, the probability that
$u-m^Y(u)\leq \delta$ for some $u$ in an interval of unit
length is of order $1/\ln\frac{1}{\delta}$
(Proposition~\ref{p_block}), whereas, for a fixed~$u$, it is of
order~$\delta$ (see Lemma~\ref{l_Y_facts}~(ii)). This is the
analogue of the fact that an $n$-step simple symmetric random walk
has a point of increase with probability of order $1/\ln n$,
see~\cite{Per96}; so,
Theorem~\ref{t_cont}~(ii) can be seen as a quantitative version
of the nonexistence of points of increase for the Brownian
motion~\cite{DEK61}. In discrete time, Theorem~\ref{t_cont}~(ii)
does not hold in general, because of lattice effects: for
instance, for the nearest-neighbour random walk on~$\Z_+$ with
constant positive drift, a.s.\ $M(t)=\bX_t$ (that is, $D_t=0$) for
infinitely many~$t$. Note that each cutpoint of the trajectory (in
the sense of~\cite{LMW22}) gives such a time~$t$; conditions for
near-critical processes on the half-line to have finitely or
infinitely many cutpoints were obtained in~\cite{LMW22}.
\end{rem}

Contrary to~$m$, the process~$M$ does depend on the clock of~$X$.
Nevertheless, its upper envelope can be described in the
scale~$L_\phi$, as soon as the running maximum is known precisely
enough:
\begin{itemize}
 \item[\textbf{(A)}] There exist a function $\chi:\R_+\to\R_+$
 such that $\chi(t)\to\infty$ as $t\to\infty$, and
 a non-increasing function $\zeta:\R_+\to(0,1)$ such that
 $\int^\infty\frac{du}{\ln(1/\zeta(u))}<\infty$ and, a.s.,
\[
 \big|L_\phi(\bX_t)-L_\phi(\chi(t))\big|\leq \zeta\big(L_\phi(\chi(t))\big)
 \qquad\text{for all large enough }t.
\]
\end{itemize}

\begin{theo}
\label{t_upper_cont}
Assume the conditions of Theorem~\ref{t_cont} and~(A), and let
$h:\R_+\to(0,1)$ be a non-increasing function. Then the probability
of the event
\[
 \Big\{L_\phi\big(\chi(t)\big)-L_\phi\big(M(t)\big)
  \leq h\big(L_\phi(\chi(t))\big)
  \text{ for arbitrarily large }t\Big\}
\]
equals~$0$ if $\int^\infty du/\ln(1/h(u))<\infty$, and
equals~$1$ if $\int^\infty du/\ln(1/h(u))=\infty$.
\end{theo}

That is, in the scale~$L_\phi$, the upper envelope of~$M$ is described
by the same integral test as the small values of the gap~$D_t$,
provided that the uncertainty about~$\bX_t$ is not seen by this
test. For the diffusions of Section~\ref{s_ex_diff} with $n\geq2$
(that is, whose drift involves at least two iterated logarithms),
(A) holds with $\chi(t)=\sqrt{t}$, and Theorem~\ref{t_upper_cont}
gives the precise behaviour of the upper envelope of~$M$
described in~\eqref{ln_n-2} below (Proposition~\ref{p_diffusion_upper});
in particular, $M(t)/\sqrt{t}\to0$ a.s. (for $n=1$, see the
discussion after Proposition~\ref{p_diffusion_upper}).

Let us comment on conventions.
We write~$\ln_k$ for the $k$-fold iterated logarithm, and
$\ln_0x=x$.
A statement depending e.g.\ on $t\in\TT$ holds \emph{for arbitrarily
large~$t$} if the set of~$t$'s where it holds is unbounded, and
\emph{for all large enough~$t$} if the set of~$t$'s where it fails
is bounded.
We write
$f\asymp g$ if $f/g$ is bounded away from~$0$ and~$\infty$
(near infinity). By $C, C', c_1,c_2,\ldots$ we denote positive
constants; those without subscripts may change from line to line,
and none of them depends on the ``running'' variables
($t$, $y$, $k$, $\delta$, etc.). Also, the constants appearing in
different conditions and lemmas (such as~$x_0$, $B$, or~$K$) need
not be the same.

The rest of the paper is organized as follows.
In Section~\ref{s_Lyapunov} we show how to obtain~(H), (H${}^\pm$),
(P), (E), and~(G) by means of Lyapunov functions. In
Section~\ref{s_proofs}
we prove Theorems~\ref{t_space}, \ref{t_time},
and~\ref{t_onesided}. Section~\ref{s_cont} contains the proof of
Theorem~\ref{t_cont}. In Section~\ref{s_upper} we prove the results
on the upper envelope (Theorems~\ref{t_upper}
and~\ref{t_upper_cont}),
and give a criterion for lower bounds
on the upper envelope (Theorem~\ref{t_lower_upper}). In
Section~\ref{s_examples} we discuss
the examples: slightly transient diffusions, their discrete-time
counterparts, and the conditioned two-dimensional simple random
walk.

\section{Lyapunov functions}
\label{s_Lyapunov}
In this section we show how conditions~(H), (H${}^\pm$), (P), (E),
and~(G) can be obtained by means of Lyapunov functions. The next result is a two-sided version of Lemma~2.5.10
of~\cite{MPW16}. Recall that
$\tau_{y,v} = \inf\{t\geq \sigma_y : X_t\leq v\}$.

\begin{lem}
\label{l_Lyapunov_H}
Let $x_0>x_*$, and let $\psi_+,\psi_-:(x_*,\infty)\to(0,\infty)$
be bounded non-increasing functions.
\begin{itemize}
 \item[(i)] Assume that, for all $x_0\leq v<y$, the process
  $\big(\psi_+(X_{(\sigma_y+s)\wedge\tau_{y,v}}), s\in\TT\big)$ is
  a supermartingale with respect to the
  filtration~$(\F_{\sigma_y+s}, s\in\TT)$. Then, for all
  $x_0\leq v<y$, a.s.,
\[
 \IP\big[\tau_{y,v}<\infty\mid\F_{\sigma_y}\big]
  \leq \frac{\psi_+(X_{\sigma_y})}{\psi_+(v)}.
\]
 \item[(ii)] Assume that~$\psi_-$ is continuous if $\TT=\R_+$,
  that, for all $x_0\leq v<y$, the process
  $\big(\psi_-(X_{(\sigma_y+s)\wedge\tau_{y,v}}), s\in\TT\big)$ is
  a submartingale with respect to the
  filtration~$(\F_{\sigma_y+s}, s\in\TT)$, and that, for
  some $K_1\geq 1$, we have
  $\psi_-(X_{\tau_{y,v}})\leq K_1\psi_-(v)$ on
  $\{\tau_{y,v}<\infty\}$. Then, for all $x_0\leq v<y<z$, a.s.,
\[
 \IP\big[\tau_{y,v}<\sigma_z\mid\F_{\sigma_y}\big]
  \geq \frac{\psi_-(X_{\sigma_y})-\psi_-(z)}{K_1\psi_-(v)}.
\]
\end{itemize}
Consequently, if the assumptions of~(i) and~(ii) hold and
$K_0^{-1}\phi\leq\psi_\pm\leq K_0\phi$ on $[x_0,\infty)$ for
some $\phi\in\Phi$ and $K_0\geq 1$, then~(H) holds with this~$\phi$
and $K=K_0^2K_1$.
\end{lem}

When $\TT=\Z_+$, the supermartingale assumption in~(i) and
the submartingale assumption in~(ii) hold if, for all~$t$, on
$\{X_t>x_0\}$,
\begin{equation}
\label{drift_phi_pm}
 \IE\big[\psi_+(X_{t+1})-\psi_+(X_t)\mid \F_t\big] \leq 0
 \leq \IE\big[\psi_-(X_{t+1})-\psi_-(X_t)\mid \F_t\big].
\end{equation}
The condition on $\psi_-(X_{\tau_{y,v}})$ is automatic (with
$K_1=1$) when $\TT=\R_+$; in general, it controls the
``undershoot'' on returning below~$v$.

\begin{proof}[Proof of Lemma~\ref{l_Lyapunov_H}]
Abbreviate $\tau=\tau_{y,v}$.

For the first part of the lemma, observe that, 
since the supermartingale in~(i) is nonnegative and
$X_\tau\leq v$ on $\{\tau<\infty\}$, we have
\[
 \psi_+(X_{\sigma_y}) \geq
 \IE\big[\psi_+(X_\tau)\1{\tau<\infty}\mid \F_{\sigma_y}\big]
 \geq \psi_+(v)\IP[\tau<\infty \mid \F_{\sigma_y}].
\]

Now, let us prove~(ii). By transience, $\sigma_z<\infty$ a.s.; also,
$\sigma_z-\sigma_y$ is a stopping time with respect to
$(\F_{\sigma_y+s}, s\in\TT)$. So, by the optional stopping theorem
(recall that~$\psi_-$ is continuous if $\TT=\R_+$), the process
$\big(\psi_-(X_{(\sigma_y+s)\wedge\tau\wedge\sigma_z}), s\in\TT\big)$
is a bounded submartingale which is eventually equal to
$\psi_-(X_{\tau\wedge\sigma_z})$. Since $\tau\neq\sigma_z$,
$\psi_-(X_\tau)\leq K_1\psi_-(v)$ on $\{\tau<\sigma_z\}$, and
$\psi_-(X_{\sigma_z})\leq\psi_-(z)$, we obtain
\[
 \psi_-(X_{\sigma_y}) \leq
 \IE\big[\psi_-(X_{\tau\wedge\sigma_z})\mid \F_{\sigma_y}\big]
 \leq K_1\psi_-(v)\IP[\tau<\sigma_z \mid \F_{\sigma_y}]
  + \psi_-(z).
\]

The last claim follows from~(i) and from~(ii) with $z\to\infty$,
since $\{m(y)\leq v\}=\{\tau<\infty\}$, $X_{\sigma_y}\geq y>x_0$,
$\{\tau<\sigma_z\}\uparrow\{\tau<\infty\}$, and
$\psi_-(z)\leq K_0\phi(z)\to0$.
\end{proof}

By Lemma~\ref{l_Lyapunov_H} (recall that $X_{\sigma_y}\geq y>x_0$),
if~$\psi_+$ is as in Lemma~\ref{l_Lyapunov_H}~(i) and
$K_0^{-1}\phi_+\leq\psi_+\leq K_0\phi_+$ on~$[x_0,\infty)$ for
some $\phi_+\in\Phi$, then (H${}^+$) holds with this~$\phi_+$ and
$K=K_0^2$; similarly, if~$\psi_-$ is as in
Lemma~\ref{l_Lyapunov_H}~(ii) and
$K_0^{-1}\phi_-\leq\psi_-\leq K_0\phi_-$ on~$[x_0,\infty)$ for
some $\phi_-\in\Phi$, then (H${}^-$) holds with this~$\phi_-$ and
$K=K_0^2K_1$. No comparability between~$\phi_+$ and~$\phi_-$ is
needed.

Now, we turn to~(P). The upper bound there is trivial
when $\TT=\Z_+$ and the jumps of~$X$ are bounded from above; in
general, it can be obtained by means of an increasing Lyapunov
function, see e.g.\ Theorem~2.8.1 of~\cite{MPW16}. For the lower
bound, we use the following result, which is
similar in spirit to Theorem~2.8.3 and Lemmas~3.10.5--3.10.6
of~\cite{MPW16}; the difference is that it allows the drift
condition to fail on a bounded set at no cost,
thanks to transience.

\begin{lem}
\label{l_Lyapunov_P}
Let $f:\R_+\to\R_+$ be a continuous non-decreasing function such
that $f(x)\leq x^q$ for all large enough~$x$, where $q>0$. Assume
that, for some $\nu>0$ and $x_0\geq 0$, for every $s\in\TT$ the
process $\big(f(X_{t\wedge\rho_s})-\nu(t\wedge\rho_s), t\geq s\big)$
is a local submartingale, where $\rho_s=\inf\{t\geq s: X_t<x_0\}$.
In the case $\TT=\Z_+$, assume also that the jumps of~$X$
are bounded from above by a constant~$B$.
Then there exists $c>0$ such that, a.s.,
$\bX_t\geq c\big(t/\ln\ln t\big)^{1/q}$
for all large enough~$t$.
\end{lem}

When $\TT=\Z_+$, the assumption of Lemma~\ref{l_Lyapunov_P} holds if
$\IE[f(X_{t+1})-f(X_t)\mid\F_t]\geq \nu$ on $\{X_t\geq x_0\}$
(and $f(X_t)$ is integrable for all~$t$).

\begin{proof}
Put $B=0$ if $\TT=\R_+$, and let~$y$ be large. Let $r\in\TT$; on
the event $\{\sigma_y>r\}\in\F_r$ we have $X_t\leq y+B$ for all
$t\in[r,\sigma_y]$, so the optional stopping theorem (applied
conditionally on~$\F_r$, on this event, at the time
$\sigma_y\wedge\rho_r\wedge r'$, and then sending~$r'$
to infinity) gives
\[
 \nu\,\IE\big[\sigma_y\wedge\rho_r-r\mid\F_r\big]
  \leq f(y+B) \leq (2y)^q
  \qquad\text{on }\{\sigma_y>r\}.
\]
Let $H_y=\lceil 2^{q+1}y^q/\nu\rceil$, and fix $s\in\N$. For
$k\geq0$, on the event $\{\sigma_y\wedge\rho_s>s+kH_y\}$ we have
$\rho_s=\rho_{s+kH_y}$, so, by the above (with $r=s+kH_y$) and
Chebyshev's inequality, the conditional probability
given~$\F_{s+kH_y}$ that $\sigma_y\wedge\rho_s>s+(k+1)H_y$ is at
most~$\frac{1}{2}$. Therefore,
\[
 \IP\big[\sigma_y\wedge\rho_s>s+kH_y\big]\leq 2^{-k}
 \qquad\text{for all } k\geq0.
\]
Applying this with $y=2^j$ and $k=\lceil 2\log_2 j\rceil$, and using
the Borel--Cantelli lemma, we obtain that, a.s., for all $s\in\N$,
\[
 \sigma_{2^j}\wedge\rho_s\leq s+C2^{jq}\ln j
 \qquad\text{for all large enough } j.
\]
By transience, a.s.\ there exists
$s\in\N$ such that $\rho_s=\infty$; for such~$s$, all large
enough~$j$, and $y\in(2^{j-1},2^j]$ we then have
$\sigma_y\leq \sigma_{2^j}\leq s+C2^{jq}\ln j\leq C'y^q\ln\ln y$.
Since $\sigma_y\leq t$ implies $\bX_t\geq y$, taking
$y=c\big(t/\ln\ln t\big)^{1/q}$ with $c^qC'<1$ (so that
$C'y^q\ln\ln y\leq t$ for large~$t$), we obtain the claim.
\end{proof}

Finally, we show how~(E) and~(G) may be obtained.

\begin{lem}
\label{l_Lyapunov_E}
Let $\psi:(x_*,\infty)\to(0,\infty)$ be a non-increasing function
such that $\psi(x)\to0$ as $x\to\infty$, and let $B\geq0$ and
$x_0>x_*+B$. For $t\in\TT$ and $v\geq x_0$, abbreviate
$\tau=\inf\{s\geq t: X_s\leq v\}$. Assume that, for all such~$t$
and~$v$, the process
$\big(\psi(X_{(t+s)\wedge\tau})\1{X_t>v}, s\in\TT\big)$ is
a submartingale with respect to $(\F_{t+s}, s\in\TT)$, and that
$X_\tau\geq v-B$ on $\{X_t>v,\tau<\infty\}$.
Then~(E) holds with $\LL=L_\psi$ (on $[x_0-B,\infty)$).
\end{lem}

\begin{proof}
Fix $t\in\TT$ and $v\geq x_0$. The process
$\big(\psi(X_{(t+s)\wedge\tau})\1{X_t>v}, s\in\TT\big)$ takes
values in $[0,\psi(v-B)]$ and,
by transience, it converges a.s.\ to
$\psi(X_\tau)\1{\tau<\infty, X_t>v}$. So, on $\{X_t>v\}$,
\[
 \psi(X_t)\leq \IE\big[\psi(X_\tau)\1{\tau<\infty}\mid\F_t\big]
 \leq \psi(v-B)\IP[\tau<\infty\mid\F_t].
\]
Since $\{M(t)>v\}\subset\{\tau=\infty\}$, using
$1-e^{-s}\leq s$, we obtain that, on $\{X_t>v\}$,
\[
 \IP\big[M(t)>v\mid\F_t\big]\leq
 1-\frac{\psi(X_t)}{\psi(v-B)}\leq
 \ln\frac{\psi(v-B)}{\psi(X_t)}=\LL(X_t)-\LL(v-B).
\]
\end{proof}

When $\TT=\Z_+$, the assumption of Lemma~\ref{l_Lyapunov_E}
holds if, for all~$s$, $X_{s+1}\geq X_s-B$ a.s.\ and
$\IE[\psi(X_{s+1})-\psi(X_s)\mid\F_s]\geq0$ on $\{X_s>x_0\}$.
When $\TT=\R_+$ and $\phi(X)$ is a local martingale, it holds with
$\psi=\phi$, $B=0$, and any $x_0>x_*$, since then the process
$\big(\phi(X_{(t+s)\wedge\tau})\1{X_t>v}, s\in\TT\big)$ is a local
martingale with values in $[0,\phi(v)]$, hence a martingale;
so, (E) holds with $\LL=L_\phi$.

\begin{lem}
\label{l_Gauss}
Let $\TT=\Z_+$, and assume that, for some $b_0,B,C_1\geq0$, we have
$X_0\leq b_0$ a.s.\ and, for all~$t$, $|X_{t+1}-X_t|\leq B$ a.s.\
and $\IE[X_{t+1}^2-X_t^2\mid\F_t]\leq C_1$ a.s. Then~(G) holds with
$C_G=(2D)^{-1}$ and $C_G^*=e^3$, where $D=\max\{8B^2,C_1,1\}$.
\end{lem}

\begin{proof}
Fix an integer $T\geq\max\{b_0^2,1\}$, let
$\alpha_s=\big(D(T+s)\big)^{-1}$, $s=0,\ldots,T$, and abbreviate
$\Delta_s=X_{s+1}-X_s$. We have $X_{s+1}^2-X_s^2=2X_s\Delta_s+\Delta_s^2$,
$\Delta_s^2\leq B^2$, and $2X_s\IE[\Delta_s\mid\F_s]\leq C_1$. So,
Hoeffding's lemma~\cite{Hoe63} (applied conditionally on~$\F_s$
to $\Delta_s\in[-B,B]$) gives, for all $\alpha>0$,
\[
 \IE\big[e^{\alpha(X_{s+1}^2-X_s^2)}\mid\F_s\big]
 \leq e^{\alpha B^2}\,\IE\big[e^{2\alpha X_s\Delta_s}\mid\F_s\big]
 \leq \exp\big(\alpha(B^2+C_1)+2B^2\alpha^2X_s^2\big).
\]
Since $D\geq 2B^2$, we have
$\alpha_{s+1}+2B^2\alpha_{s+1}^2\leq\alpha_s$, and therefore the
process
\[
 \exp\Big(\alpha_sX_s^2-(B^2+C_1)\sum_{r=1}^s\alpha_r\Big),
 \qquad s=0,\ldots,T,
\]
is a supermartingale. Since $\sum_{r=1}^T\alpha_r\leq D^{-1}\ln 2$,
$\alpha_0X_0^2\leq b_0^2/(DT)\leq1$, and
$D\geq\max\{8B^2,C_1\}$, this implies that
$\IE e^{X_T^2/(2DT)}\leq e^3$. Hence
$\IP[X_T\geq x]\leq e^3e^{-x^2/(2DT)}$ for all $x\geq0$.
\end{proof}

\section{Proofs of Theorems~\ref{t_space}, \ref{t_time},
and~\ref{t_onesided}}
\label{s_proofs}
Since~(H) implies (H${}^+$) and~(H${}^-$) with $\phi_+=\phi_-=\phi$,
Theorems~\ref{t_space} and~\ref{t_time} and
Corollary~\ref{c_limsup} are particular cases of
Theorem~\ref{t_onesided}. So, we only need to prove the latter.
In this section, we abbreviate $L_\pm=L_{\phi_\pm}$. Recall that
$L_\phi=\ln(1/\phi)$; so, for instance, the inequality
$L_\phi(y)-L_\phi(m(y))<\ln(1/g(L_\phi(y)))$ is equivalent to
$\phi(m(y))<\phi(y)/g(L_\phi(y))$. In the proofs, it is more
convenient to use the latter form.

\begin{proof}[Proof of Theorem~\ref{t_onesided}, the claims about~$m$]
(i) It suffices to prove the claim for a pointwise larger
non-increasing integrable function; so, we may assume that
$g(u)\geq e^{-u/2}$ for all~$u$ (otherwise, consider
$\max\{g(u),e^{-u/2}\}$). Let $y_k=L_+^{-1}(k)$, i.e.,
$\phi_+(y_k)=e^{-k}$, and let~$\alpha_k$ be such that
\[
  \phi_+(\alpha_k) = \frac{e^{-k-1}}{g(k)}.
\]
Since~$g$ is non-increasing and integrable, we have
$g(k)\to 0$ and $\sum_k g(k)<\infty$. So, for all large
enough~$k$, we have $e^{-k}<\phi_+(\alpha_k)\leq e^{-k/2-1}$,
that is, $x_0\leq\alpha_k<y_k$. For such~$k$, (H${}^+$) and the
fact that $\phi_+(X_{\sigma_{y_k}})\leq \phi_+(y_k)$ imply that
\[
 \IP[m(y_k)\leq \alpha_k] \leq K\frac{\phi_+(y_k)}{\phi_+(\alpha_k)}
   = eKg(k).
\]
By the Borel--Cantelli lemma, a.s., $m(y_k)>\alpha_k$ for all
large enough~$k$. Now, if $y\in[y_k,y_{k+1}]$ for such a~$k$,
then $\phi_+(y)\geq e^{-k-1}$ and $g(L_+(y))\leq g(k)$, so,
since~$m$ is non-decreasing,
\[
 \phi_+\big(m(y)\big) \leq \phi_+\big(m(y_k)\big) < \phi_+(\alpha_k)
 = \frac{e^{-k-1}}{g(k)} \leq \frac{\phi_+(y)}{g(L_+(y))}.
\]

(ii) This time, it suffices to prove the claim for a pointwise
smaller non-increasing non-integrable function; so, we may assume
that $g\leq \frac{1}{2}$ (otherwise, consider
$\min\{g,\frac{1}{2}\}$).
Let
\[
  q = \frac{\kappa}{2K^2}, \qquad \lambda = \ln\frac{1}{q},
\]
let $y_k=L_-^{-1}(\lambda k)$ for $k\geq k_0$, where~$k_0$ is large
enough (so that $\phi_-(y_k)=q^k$), and let
$\mathcal{I}=\{k: g(\lambda k)\geq q^{k/2}\}$.
Since~$g$ is non-increasing and not integrable, we have
$\sum_k g(\lambda k)=\infty$, and therefore
\begin{equation}
\label{sum_over_K}
 \sum_{k\in\mathcal{I}} g(\lambda k) = \infty.
\end{equation}
For large enough $k\in\mathcal{I}$ let~$\alpha_k$ be such that
$\phi_-(\alpha_k) = q^k/g(\lambda k)$. Then
$2q^k\leq \phi_-(\alpha_k)\leq q^{k/2}$, so
$x_0\leq\alpha_k<y_k$ if~$k$ is large enough. Let
\[
 E_k = \{\tau_{y_k,\alpha_k}<\sigma_{y_{k+1}}\}
 = \big\{\text{there exists }t\in[\sigma_{y_k},\sigma_{y_{k+1}})
 \text{ such that } X_t\leq \alpha_k\big\}
\]
for (large enough) $k\in\mathcal{I}$, and $E_k=\emptyset$
otherwise. Then $E_k\in\F_{\sigma_{y_{k+1}}}$, and
on~$E_k$ we have $m(y_k)\leq\alpha_k$, that is,
$\phi_-(m(y_k))\geq \phi_-(y_k)/g(L_-(y_k))$. So, we need to
prove that, a.s., infinitely many of the events~$E_k$ occur.

By~(H${}^-$) (with $y=y_k$, $z=y_{k+1}$, $v=\alpha_k$), we have
\[
 \IP[E_k\mid\F_{\sigma_{y_k}}]
 \geq \frac{1}{\phi_-(\alpha_k)}
 \big(K^{-1}\phi_-(X_{\sigma_{y_k}}) - Kq^{k+1}\big).
\]
By~(O), a.s., for all large enough~$k$ we have
$\phi_-(X_{\sigma_{y_k}})\geq \kappa q^k$, and then, by the
choice of~$q$,
\[
 \IP[E_k\mid\F_{\sigma_{y_k}}]
 \geq \frac{q^k}{\phi_-(\alpha_k)}\Big(\frac{\kappa}{K}-Kq\Big)
 = \frac{\kappa}{2K}\, g(\lambda k)
\]
for $k\in\mathcal{I}$. Hence, by~\eqref{sum_over_K},
$\sum_k \IP[E_k\mid\F_{\sigma_{y_k}}]=\infty$ a.s., and
L\'evy's extension of the Borel--Cantelli lemma (see
e.g.\ Theorem~2.3.19 of~\cite{MPW16}, applied with the
filtration $(\F_{\sigma_{y_{k+1}}}, k\geq k_0)$) implies that,
a.s., $E_k$ occurs for infinitely many~$k$.
\end{proof}

\begin{proof}[Proof of Theorem~\ref{t_onesided}, the claims about~$M$]
Let $\psi\in\Phi$ be a function which satisfies~(LR). First, we
claim that there exists $C_0\geq 1$ such that, a.s., for all
large enough~$t$,
\begin{equation}
\label{phi_y_t}
 C_0^{-1}\psi(t) \leq \psi(y) \leq C_0\psi(t)
 \qquad \text{whenever } y=\bX_t \text{ or } t=\sigma_y.
\end{equation}
Indeed, if $t=\sigma_y$ then $y\leq \bX_t$, and also
$y=\bX_t$ (when $\TT=\R_+$) or $y>\bX_{t-1}$
(when $\TT=\Z_+$). So, by~(P), in all cases
we have $t^{\gamma_1/2}\leq y\leq t^{\gamma_2}$ for
large~$t$, and~\eqref{phi_y_t} follows from the fact
that $\psi(x^a)\asymp\psi(x)$ for $a=\gamma_1/2$ and $a=\gamma_2$
(see the discussion after~(LR)).
Let $b=\ln C_0$, so that~\eqref{phi_y_t} means that
$|L_\psi(y)-L_\psi(t)|\leq b$. Also, \eqref{phi_y_t} implies
that~$\psi$ satisfies~(O): for all large enough~$y$, applying
\eqref{phi_y_t} with $t=\sigma_y$, first to~$\bX_t$ and then
to~$y$, we obtain
\begin{equation}
\label{O_from_P}
 \psi(X_{\sigma_y}) \geq \psi(\bX_{\sigma_y})
 \geq C_0^{-1}\psi(\sigma_y) \geq C_0^{-2}\psi(y).
\end{equation}

(i) We use the above with $\psi=\phi_+$. Since
$\int^\infty g(u)\,du<\infty$, the same holds for the
non-increasing function ${\tilde g}(u)=C_0\,g\big((u-b)^+\big)$,
and the claim about~$m$ in~(i) implies that, a.s.,
$\phi_+(m(y))<\phi_+(y)/{\tilde g}(L_+(y))$ for all large
enough~$y$. Using this with $y=\bX_t$ together
with~\eqref{sandwich} and~\eqref{phi_y_t},
we obtain for all large enough~$t$
\[
 \phi_+\big(M(t)\big) \leq \phi_+\big(m(\bX_t)\big)
 < \frac{\phi_+(\bX_t)}{C_0\,g\big((L_+(\bX_t)-b)^+\big)}
 \leq \frac{\phi_+(t)}{g(L_+(t))}.
\]

(ii) Now, we use the above with $\psi=\phi_-$; in particular,
$\phi_-$ satisfies~(O) by~\eqref{O_from_P}. Since
$\int^\infty g(u)\,du=\infty$, the same holds for
${\tilde g}(u)=C_0^{-1}g(u+b)$, and
the claim about~$m$ in~(ii) implies that, a.s.,
$\phi_-(m(y_k))\geq \phi_-(y_k)/{\tilde g}(L_-(y_k))$ for
infinitely many~$k$. Let $t_k=\sigma_{y_k}$; then
$t_k\to\infty$ and $M(t_k)=m(y_k)$ by~\eqref{sandwich},
so, by~\eqref{phi_y_t}, for infinitely many~$k$
\[
 \phi_-\big(M(t_k)\big)
 \geq \frac{C_0\phi_-(y_k)}{g(L_-(y_k)+b)}
 \geq \frac{\phi_-(t_k)}{g(L_-(t_k))}.
\]
\end{proof}

\begin{proof}[Proof of Theorem~\ref{t_onesided}, the limsup claims]
The claim about~$M$ in~(i) with $g(u)=u^{-1}(\ln u)^{-1-\eps}$
for $u\geq e$ (and $g(u)=e^{-1}$ for $u<e$) implies that
$L_+(t)-L_+(M(t))< \ln L_+(t)+(1+\eps)\ln\ln L_+(t)$ for all
large enough~$t$. This proves the limsup claim in~(i); the
claim about the limit follows from it and the fact that
$L_+(M(t))\leq L_+(\bX_t)\leq L_+(t)+b$, see~\eqref{phi_y_t}.
Finally, the claim about~$M$ in~(ii) with $g(u)=\min\{u^{-1},1\}$
implies that $L_-(t)-L_-(M(t))\geq \ln L_-(t)$ for arbitrarily
large~$t$.
\end{proof}

\begin{rem}
\label{r_polynomial}
The proof of Theorem~\ref{t_time} uses that the integral test is
insensitive to the change $g\mapsto Cg(\,\cdot+C')$, and that,
under~(LR), replacing~$t$ by a power of~$t$ changes~$L_\phi(t)$ by
$O(1)$, see~\eqref{phi_y_t}. In the ``polynomial'' case
$\phi(x)\asymp x^{-\theta}$ (e.g., Bessel processes of
dimension $\theta+2$) the latter fails, although
Theorem~\ref{t_space} still applies: if (H) and~(O) hold (as is
the case for Bessel processes; note that, without~(LR), (O) does
not follow from~(P)), then, for a non-increasing~$G$,
a.s., $m(y)\leq yG(\ln y)$ for arbitrarily large~$y$ if and only
if $\int^\infty G(u)^\theta\,du=\infty$. However, the passage
to~$M$ is not automatic anymore, since the fluctuations of $\bX_t$
around~$\sqrt{t}$ (governed by the laws of the iterated logarithm)
are seen by the test. For the classical examples with diffusive
scaling (Bessel processes, random walks), the correct result is
then a test of Dvoretzky--Erd\H{o}s type,
cf.~\cite{CFR09a,DE51,KLL94}; to obtain
it by the present method one would need to control $\sigma_y$
and~$m(y)$ jointly. Theorem~3.10.1 of~\cite{MPW16} is
a (non-sharp) result obtained in this way.
\end{rem}

\section{Continuous processes: proof of Theorem~\ref{t_cont}}
\label{s_cont}
In this section, we abbreviate $L=L_\phi$, where~$\phi$ is the
function from Theorem~\ref{t_cont}. We start with the proof of the
first claims of the theorem.

\begin{proof}[Proof of Theorem~\ref{t_cont}, (H) and (i)]
Let $x_0\leq v<y$, and abbreviate $\tau=\tau_{y,v}$. The process
$\big(\phi(X_{(\sigma_y+s)\wedge\tau}), s\geq 0\big)$ is
a local martingale with values in $(0,\phi(v)]$, hence a
bounded martingale; by transience, it converges to
$\phi(v)\1{\tau<\infty}$. Since $X_{\sigma_y}=y$, this
shows that
\[
 \IP[m(y)\leq v\mid\F_{\sigma_y}]=\frac{\phi(y)}{\phi(v)}.
\]

Let us prove~(i). By It\^o's formula,
\[
 \ln\phi(X_t) = \ln\phi(x_0) + N_t - \frac{1}{2}\langle N\rangle_t,
 \qquad \text{where }
  N_t = \int_0^t \frac{d\phi(X_s)}{\phi(X_s)}
\]
is a continuous local martingale. On the event
$\{\langle N\rangle_\infty<\infty\}$ the limit of~$N_t$ exists
and is finite (see e.g.\ Proposition~IV.1.26 of~\cite{RY99}),
which is incompatible with transience; so,
$\langle N\rangle_\infty=\infty$ a.s. By the
Dambis--Dubins--Schwarz theorem \cite[Theorem~V.1.6]{RY99},
there exists a standard Brownian motion~$W$ such that
$-N_t=W_{\langle N\rangle_t}$ for all~$t$. Then, with
$A_t:=\langle N\rangle_t$,
\[
 L(X_t) = L(x_0) + W_{A_t} + \frac{A_t}{2} = Y_{A_t}.
\]
Since $t\mapsto A_t$ is continuous, non-decreasing, and maps
$\R_+$ onto~$\R_+$, we have $A_{\sigma_y}=\sigma^Y_{L(y)}$ and
$\{A_t: t\geq\sigma_y\}=[\sigma^Y_{L(y)},\infty)$, which
implies~(i).
\end{proof}

So, we need to study $Y_r=y_0+W_r+\frac{r}{2}$. Let~$(\F^Y_r)$
be its natural filtration, and denote
\[
 \Lambda_u = u - m^Y(u), \qquad
 \G_u = \sigma\big(Y_{\sigma^Y_u+r}, r\geq 0\big), \qquad
 \rho(x) = 1-e^{-x}
\]
for $u\geq y_0$ and $x\in[0,\infty]$ (so that $\rho(\infty)=1$).
Until the end of the proof of Proposition~\ref{p_test_Y}, we
write~$\sigma_u$ and~$m$ for $\sigma^Y_u$ and~$m^Y$. For $v<u\leq z\leq\infty$ define
the event
\[
 \Xi(u,z,v) = \Big\{\inf_{r\in[\sigma_u,\sigma_z]}Y_r>v\Big\}
\]
(with $\sigma_\infty:=\infty$), so that
$\Xi(u,\infty,v)=\{m(u)>v\}$. The following facts are elementary
consequences of the strong Markov property and of the fact that
$e^{-Y}$ is a martingale:

\begin{lem}
\label{l_Y_facts}
\begin{itemize}
 \item[(i)] For $y_0\leq u\leq u'$ we have $\G_{u'}\subset\G_u$,
 and~$\G_u$ is independent of~$\F^Y_{\sigma_u}$.
 \item[(ii)] For $v<u\leq z\leq\infty$, $u\geq y_0$, we have
 $\IP[\Xi(u,z,v)]=\rho(u-v)/\rho(z-v)$. In particular,
 $\Lambda_u$ is an Exponential(1) random variable.
 \item[(iii)] For $v<u<u'\leq z\leq \infty$, $u\geq y_0$,
 we have
 $\Xi(u,z,v) = \Xi(u,u',v)\cap \Xi(u',z,v)$, where
 $\Xi(u,u',v)\in\F^Y_{\sigma_{u'}}$ and $\Xi(u',z,v)\in\G_{u'}$
 are independent.
\end{itemize}
\end{lem}

We will also use the following elementary inequalities:
\begin{equation}
\label{rho_bounds}
 \frac{x}{4}\leq \rho(x)\leq x \quad \text{for } x\in[0,3],
 \qquad \text{and} \qquad \rho(x)\geq \frac{1}{2}
 \quad \text{for } x\geq 1.
\end{equation}
The next result is the key one. To prove it, we count the points
of a grid of mesh~$\delta$ at which~$\Lambda$ is small: the
expected number of such points is of order~$1$, but, given that
there is at least one of them, conditioning on the last one shows
that the expected number of the earlier ones is of
order~$\ln\frac{1}{\delta}$ (a harmonic sum; in part~(i), the grid
starts one unit to the left of the interval in question, so that
there are always at least $\delta^{-1}$ earlier grid points).

\begin{prop}
\label{p_block}
There exist $c_1,c_2>0$ such that for all
$\delta\in(0,\frac{1}{2}]$ and $k\geq y_0+1$ the following holds.
\begin{itemize}
 \item[(i)] We have
\[
  \IP\big[\text{there exists }u\in[k,k+1] \text{ such that }
 \Lambda_u\leq\delta\big]
 \leq \frac{c_2}{\ln\frac{1}{\delta}}.
\]
 \item[(ii)] With $u_i=k+i\delta$, we have
\[
  \IP\big[\text{there exists an integer } i\in[0,\delta^{-1}]
  \text{ such that }
 \Lambda_{u_i}<\delta\big]
 \geq \frac{c_1}{\ln\frac{1}{\delta}}.
\]
\end{itemize}
\end{prop}

\begin{proof}
(i) Let $w_i=k-1+i\delta$, $J=\{i\geq 0: w_i<k+1+\delta\}$,
$I=\{i\in J: w_i\geq k\}$, and consider the events
$A_i=\Xi(w_i,\infty,w_i-2\delta)$, $i\in J$. If~$u$ is as in the
event of interest and~$i$ is the smallest index such
that $w_i\geq u$, then $i\in I$ and~$A_i$ occurs
(because $m(w_i)\geq m(u)\geq u-\delta>w_i-2\delta$).
So, it is enough to obtain an upper bound on the probability
of $U:=\bigcup_{i\in I}A_i$.

Let $N=\sum_{i\in J}\1{A_i}$. Since $|J|\leq 2\delta^{-1}+2$, by
Lemma~\ref{l_Y_facts}~(ii) and~\eqref{rho_bounds} we have
\begin{equation}
\label{EN_upper}
 \IE N = \sum_{i\in J}\rho(2\delta)
  \leq (2\delta^{-1}+2)\times 2\delta \leq C.
\end{equation}
On the other hand, on~$U$ let
$i_*=\max\{i\in I: A_i\text{ occurs}\}$.
For $i\in I$ and $j<i$, by Lemma~\ref{l_Y_facts}~(iii)
(note that $w_j-2\delta<w_i-2\delta$, so
$A_i\subset \Xi(w_i,\infty,w_j-2\delta)$) we have
$A_j\supset \Xi(w_j,w_i,w_j-2\delta)\cap A_i$, and the event
$\{i_*=i\}\subset A_i$ belongs to~$\G_{w_i}$.
Therefore, by Lemma~\ref{l_Y_facts}~(ii)--(iii)
and~\eqref{rho_bounds},
\begin{align*}
 \IE N &\geq \sum_{i\in I}\IE\Big[\1{i_*=i}
  \Big(1+\sum_{j<i}\1{\Xi(w_j,w_i,w_j-2\delta)}\Big)\Big]\\
  &= \sum_{i\in I}\IP[i_*=i]
  \Big(1+\sum_{j<i}\frac{\rho(2\delta)}{\rho((i-j+2)\delta)}\Big)\\
  &\geq \IP[U]\Big(1+\frac{1}{2}\sum_{\ell=1}^{\lceil\delta^{-1}\rceil}
   \frac{1}{\ell+2}\Big)
  \geq \frac{1}{2}\,\IP[U]\ln\frac{1}{\delta},
\end{align*}
where we used that $i\geq \delta^{-1}$ for $i\in I$.
Together with~\eqref{EN_upper}, this proves~(i).

(ii) Let $A'_i=\{\Lambda_{u_i}<\delta\}=\Xi(u_i,\infty,u_i-\delta)$,
$N'=\sum_{0\leq i\leq \delta^{-1}}\1{A'_i}$, and, on $\{N'\geq1\}$,
let $i'_*=\max\{i: A'_i\text{ occurs}\}$.
By Lemma~\ref{l_Y_facts}~(ii) and~\eqref{rho_bounds},
$\IP[A'_i]=\rho(\delta)\geq\frac{\delta}{4}$, so
$\IE N'\geq\frac{1}{4}$. On the other hand, as in the proof of~(i),
for $j<i$ we have
$A'_j\cap\{i'_*=i\}=\Xi(u_j,u_i,u_j-\delta)\cap\{i'_*=i\}$, and
$\{i'_*=i\}\in\G_{u_i}$. Therefore, by Lemma~\ref{l_Y_facts}~(ii)--(iii)
and~\eqref{rho_bounds},
\begin{align*}
 \IE N' &= \sum_{i}\IP[i'_*=i]
  \Big(1+\sum_{j<i}\frac{\rho(\delta)}{\rho((i-j+1)\delta)}\Big)\\
  &\leq \IP[N'\geq1]\Big(1+4\sum_{\ell=1}^{\lfloor\delta^{-1}\rfloor}
   \frac{1}{\ell+1}\Big)
  \leq C\,\IP[N'\geq1]\ln\frac{1}{\delta},
\end{align*}
which implies~(ii).
\end{proof}

To prove the divergent part of the next result, we use the
following elementary observation (which will also be used in
Section~\ref{s_upper}).

\begin{lem}
\label{l_Levy}
Let $({\mathcal E}_k, k\geq1)$ be a filtration, and let $A_k\in{\mathcal E}_k$ and
$A'_k\in\sigma\big(\bigcup_j{\mathcal E}_j\big)$, $k\geq1$, be events such
that, for some $c>0$ and all~$k$, $\IP[A'_k\mid{\mathcal E}_k]\geq c$ a.s.\
on~$A_k$. Then, a.s.\ on the event
$\{A_k \text{ occurs for infinitely many }k\}$, the events
$A_k\cap A'_k$ occur for infinitely many~$k$.
\end{lem}

\begin{proof}
Fix~$k_0$, and let $V=\bigcup_{k\geq k_0}(A_k\cap A'_k)$. For
$k\geq k_0$ we have, a.s.\ on~$A_k$,
$\IP[V\mid{\mathcal E}_k]\geq\IP[A_k\cap A'_k\mid{\mathcal E}_k]
=\IP[A'_k\mid{\mathcal E}_k]\geq c$. Since
$V\in\sigma\big(\bigcup_j{\mathcal E}_j\big)$, by L\'evy's upward
theorem (see e.g.\ \cite[Section~14.2]{Wil91}) we have
$\IP[V\mid{\mathcal E}_k]\to\1{V}$ a.s.\ as $k\to\infty$. Therefore,
a.s.\ on the event $\{A_k \text{ occurs for infinitely many }k\}$,
we have $\1{V}\geq c$, that is, $V$ occurs. Since~$k_0$ is
arbitrary, the claim follows.
\end{proof}

\begin{prop}
\label{p_test_Y}
For any non-increasing function $h:\R_+\to(0,1)$,
\[
 \IP\big[\Lambda_u \leq h(u)
  \text{ for arbitrarily large }u\big]
  = \begin{cases}
     0, & \text{if } \int^\infty \frac{du}{\ln(1/h(u))}<\infty,\\[3pt]
     1, & \text{if } \int^\infty \frac{du}{\ln(1/h(u))}=\infty.
    \end{cases}
\]
\end{prop}

\begin{proof}
Assume first that the integral converges. Since~$h$ is
non-increasing, we have $h(u)\to 0$ and
$\sum_k (\ln\frac{1}{h(k)})^{-1}<\infty$. For all large
enough~$k$ (so that $h(k)\leq\frac{1}{2}$),
Proposition~\ref{p_block}~(i) with $\delta=h(k)$ gives
\[
 \IP\big[\text{there exists }u\in[k,k+1] \text{ such that }
  \Lambda_u\leq h(u)\big] \leq \frac{c_2}{\ln\frac{1}{h(k)}},
\]
and we conclude by the Borel--Cantelli lemma.

Assume now that the integral diverges. For integer $k\geq y_0+1$
let $\delta_k=\min\{\frac{1}{2},h(k+1)\}$ and $u_i=k+i\delta_k$,
and let~$C_k$ be the event that
\[
 \min_{r\in[\sigma_{u_i},\sigma_{k+3}]}Y_r>u_i-\delta_k
 \qquad\text{for some integer } i\in[0,\delta_k^{-1}].
\]
Since~$C_k$ contains the event of Proposition~\ref{p_block}~(ii)
(with $\delta=\delta_k$), we have
$\IP[C_k]\geq c_1/\ln\frac{1}{\delta_k}$; since~$h$ is
non-increasing, $\sum_j(\ln\frac{1}{\delta_{3j}})^{-1}=\infty$.
The events~$C_{3j}$ depend on the pieces of the trajectory of~$Y$
between the times~$\sigma_{3j}$ and~$\sigma_{3j+3}$, so, by the
strong Markov property, they are independent; by the
Borel--Cantelli lemma, a.s., $C_{3j}$ occurs for infinitely
many~$j$. Next, let ${\mathcal E}_j=\F^Y_{\sigma_{3j+3}}$ and
$A'_j=\{\inf_{r\geq\sigma_{3j+3}}Y_r>3j+1\}$; by
Lemma~\ref{l_Y_facts}~(i)--(ii),
$\IP[A'_j\mid{\mathcal E}_j]=1-e^{-2}$. So, by Lemma~\ref{l_Levy}, a.s.,
$C_{3j}\cap A'_j$ occurs for infinitely many~$j$. On
$C_k\cap A'_j$, $k=3j$, there exists~$i$ such that
$m(u_i)>\min\{u_i-\delta_k,k+1\}=u_i-\delta_k$, that is,
$\Lambda_{u_i}<\delta_k\leq h(u_i)$.
\end{proof}

\begin{proof}[Proof of Theorem~\ref{t_cont}~(ii)]
By~(i), we have $L(y)-L(m(y))=\Lambda_{L(y)}$ for all
$y\geq x_0$.

Assume first that the integral diverges. By
Proposition~\ref{p_test_Y}, a.s.\ there exist arbitrarily
large~$y$ such that $L(y)-L(m(y))\leq h(L(y))$. For
$t=\sigma_y$ we have $\bX_t=y$ and $M(t)=m(y)$, so
$D_t\leq h(L(\bX_t))$; also, $\sigma_y\to\infty$ as $y\to\infty$.

Now, assume that the integral converges; then
$h(u)\to 0$, and the integral also converges for the function
${\tilde h}(u)=\min\{2h((u-1)^+),\frac{1}{2}\}$. So,
by Proposition~\ref{p_test_Y}, a.s., there is~$u_0$ such that
$\Lambda_u>{\tilde h}(u)$ for all $u\geq u_0$.
Let~$t$ be so large that $u:=L(\bX_t)\geq u_0$ and
$h(u)\leq\frac{1}{4}$. For $u'\in(u,u+1)$,
by~\eqref{sandwich},
\[
 L\big(M(t)\big) \leq L\big(m(L^{-1}(u'))\big)
 = u'-\Lambda_{u'} < u'-{\tilde h}(u') \leq u'-2h(u).
\]
Sending~$u'$ to~$u$, we obtain $D_t\geq 2h(L(\bX_t))>h(L(\bX_t))$.
\end{proof}

\begin{proof}[Proof of Corollary~\ref{c_gap}]
For $\eps\geq0$, let $h_\eps(u)=\exp\big(-u(\ln u)^{1+\eps}\big)$
for $u\geq e$, and $h_\eps(u)=e^{-e}$ for $u<e$; then the integral
$\int^\infty du/\ln(1/h_\eps(u))$ diverges for $\eps=0$ and
converges for $\eps>0$. Also, for $u\geq e$, the inequality
$D_t\leq h_\eps(u)$ is equivalent to
$\ln\ln\frac{1}{D_t}\geq\ln u+(1+\eps)\ln\ln u$. So, by
Theorem~\ref{t_cont}~(ii) applied with $h=h_0$, the limsup in
question is a.s.\ at least~$1$, and, applied with $h=h_\eps$,
$\eps>0$, it is a.s.\ at most $1+\eps$.
\end{proof}

\section{Upper envelope}
\label{s_upper}
We start with the proofs of Theorems~\ref{t_upper}
and~\ref{t_upper_cont}.

\begin{proof}[Proof of Theorem~\ref{t_upper}]
To bound the probability that $M(t)>v$, we split the possible
values of~$X_t$ into bands: on the event that~$X_t$ lies in a given
band, (E) bounds the conditional probability of escape by a
(capped) increment of~$\LL$, and~(G) bounds the probability of
this event. Then, we apply the Borel--Cantelli lemma along a
geometric sequence of times, and use the monotonicity of~$M$
between these times.

Fix $A>1/C_G$, choose $q>1$ and $p>1$ such that $p<C_GA/q^2$, and
let $c=\frac{1}{2}\big(C_G/q^2-p/A\big)>0$. Let
\[
 t_k=\lceil q^k\rceil, \qquad x_k=\sqrt{t_k}, \qquad
 u_k=\LL(x_k), \qquad v_k=\big(At_k\ln u_k\big)^{1/2}.
\]
Since $\LL(x)\to\infty$ as $x\to\infty$, there exists~$k_0$ such
that, for all $k\geq k_0$, we have $u_k\geq1$, $t_k\geq t_0$,
$t_{k+1}\leq q^2t_k$, and $v_k-B\geq x_k\geq x_0$.

Fix $k\geq k_0$, and let $T=t_{k+1}$. Since $M(T)\leq X_T$
and $v_k>x_k$, the event $\{M(T)>v_k\}$ is contained in the union
over $h\geq0$ of the events $\{M(T)>v_k, X_T\in J_h\}$, where
$J_h=[x_{k+h},x_{k+h+1})\cap(v_k,\infty)$. Since~$\LL$ is
non-decreasing and $v_k-B\geq x_k$, (E) implies that, on
$\{X_T\in J_h\}$,
\[
 \IP\big[M(T)>v_k\mid\F_T\big]
 \leq\min\big\{1,\LL(X_T)-\LL(v_k-B)\big\}
 \leq\min\{1,u_{k+h+1}-u_k\}.
\]
On the other hand, since $t_{k+h}\geq q^ht_k/2$ and
$T\leq q^2t_k$, (G) gives
\[
 \IP[X_T\in J_h]\leq C_G^*\exp\Big(-\frac{C_G}{q^2}
 \max\Big\{A\ln u_k,\frac{q^h}{2}\Big\}\Big)
 \leq C_G^*u_k^{-p}e^{-cq^h},
\]
where in the last step we used that
$\max\{a_1,a_2\}\geq\lambda a_1+(1-\lambda)a_2$ with
$\lambda=pq^2/(C_GA)\in(0,1)$. Therefore,
\begin{equation}
\label{M_t_v}
 \IP\big[M(t_{k+1})>v_k\big]\leq C_G^*\sum_{h\geq0}e^{-cq^h}
 u_k^{-p}\min\{1,u_{k+h+1}-u_k\}.
\end{equation}
Let us show that the right-hand side of~\eqref{M_t_v} is summable
in~$k$. For $1\leq s\leq s'$ we have
$s^{-p}\min\{1,s'-s\}\leq 2^p\int_s^{s'}r^{-p}\,dr$ (integrate over
$[s,\min\{s',s+1\}]$, and use that $s+1\leq 2s$). Fix $h\geq0$; for
each residue class of $k\geq k_0$ modulo $h+1$, the intervals
$[u_k,u_{k+h+1}]$ with~$k$ in this class have disjoint interiors,
since $(u_k)$ is non-decreasing. Therefore,
\[
 \sum_{k\geq k_0}u_k^{-p}\min\{1,u_{k+h+1}-u_k\}
 \leq (h+1)\,2^p\int_1^\infty r^{-p}\,dr=\frac{(h+1)2^p}{p-1},
\]
and, since $\sum_h(h+1)e^{-cq^h}<\infty$, the right-hand side
of~\eqref{M_t_v} is summable in~$k$. By the Borel--Cantelli lemma,
a.s., $M(t_{k+1})\leq v_k$ for all large enough~$k$.

It remains to interpolate between the times~$t_k$. Since~$M$ is
non-decreasing and $t\mapsto t\ln \LL(\sqrt{t})$ is non-decreasing
for large~$t$, for $t\in[t_k,t_{k+1}]$ we obtain
$M(t)\leq M(t_{k+1})\leq v_k\leq\big(At\ln \LL(\sqrt{t})\big)^{1/2}$.
So, a.s., the limsup in question is at most~$\sqrt{A}$, and, since
$A>1/C_G$ is arbitrary, the claim follows.
\end{proof}

\begin{proof}[Proof of Theorem~\ref{t_upper_cont}]
Abbreviate $L=L_\phi$, $U_t=L(\chi(t))$, and $V_t=L(\bX_t)$, and let
$D_t=V_t-L(M(t))$ be as in Theorem~\ref{t_cont}, so that
\[
 L\big(\chi(t)\big)-L\big(M(t)\big)=D_t+U_t-V_t.
\]
Since $\int^\infty du/\ln(1/\zeta(u))<\infty$ and~$\zeta$ is
non-increasing, we have $\zeta(u)\to0$ as $u\to\infty$; therefore,
the integral also converges for the non-increasing function
${\tilde\zeta}(u)=\min\{2\zeta((u-1)^+),\frac{1}{2}\}$. So, by~(A) and
Theorem~\ref{t_cont}~(ii), a.s., for all large enough~$t$ we have
$|U_t-V_t|\leq\zeta(U_t)\leq 1$ and
$D_t>{\tilde\zeta}(V_t)=2\zeta(V_t-1)\geq2\zeta(U_t)\geq2|U_t-V_t|$.
Hence, a.s., for all large enough~$t$,
\[
 \frac{1}{2}D_t< L\big(\chi(t)\big)-L\big(M(t)\big)<\frac{3}{2}D_t
 \qquad\text{and}\qquad V_t-1\leq U_t\leq V_t+1,
\]
and therefore, since~$h$ is non-increasing,
\begin{equation}
\label{inclusions_A}
 \Big\{D_t\leq\frac{1}{2}h(V_t+1)\Big\}\subset
 \big\{L\big(\chi(t)\big)-L\big(M(t)\big)\leq h(U_t)\big\}\subset
 \big\{D_t\leq 2h(V_t-1)\big\}.
\end{equation}
If $\int^\infty du/\ln(1/h(u))<\infty$, then $h(u)\to0$, and the
integral also converges for
${\tilde h}(u)=\min\{2h((u-1)^+),\frac{1}{2}\}$; since
${\tilde h}(V_t)=2h(V_t-1)$ for all large~$t$,
Theorem~\ref{t_cont}~(ii) and the second inclusion
in~\eqref{inclusions_A} imply that the event in question has
probability~$0$. If $\int^\infty du/\ln(1/h(u))=\infty$, then the
integral also diverges for $u\mapsto\frac{1}{2}h(u+1)$, and
Theorem~\ref{t_cont}~(ii) and the first inclusion
in~\eqref{inclusions_A} imply that the event in question has
probability~$1$.
\end{proof}

Now, we turn to lower bounds on the upper envelope of~$M$. In the
``polynomial'' case $\phi(x)\asymp x^{-\theta}$, it would be enough
to find levels $y_k\uparrow\infty$ which are reached fast enough,
and to observe that, having reached~$y_k$, the process never
returns below~$\delta y_k$ with probability bounded away from~$0$
(if $\delta>0$ is small); infinitely many such escapes are then
provided by Lemma~\ref{l_Levy}. In the logarithmic scale, however,
the probability of never returning below the previous
level is typically small (for the diffusions of
Section~\ref{s_ex_diff} with $n=1$, it is of order~$1/i$ at the
level~$e^{\delta i}$), and one needs many trials in each block of
levels.
In the next result, the events~$F_i$ in~\eqref{L2} mark (fast)
arrivals at the levels~$r_i$, \eqref{L1} controls the avoidance of
the previous level up to a later arrival time, and~\eqref{L1_end}
gives the permanent escape after the end of a block.

\begin{theo}
\label{t_lower_upper}
Let $(r_i, i\geq0)$ be a strictly increasing sequence such that
$r_i\to\infty$, and, for $i\geq1$, abbreviate $T_i=\sigma_{r_i}$,
$\HH_i=\F_{T_i}$, and
$\tau_i=\tau_{r_i,r_{i-1}}=\inf\{t\geq T_i: X_t\leq r_{i-1}\}$.
Assume that there exist $i_0\geq1$ and $0<c_*\leq C_*<\infty$
such that, a.s.,
\begin{equation}
\label{L1}
 \frac{c_*}{1+j-i}\leq\IP[T_j<\tau_i\mid\HH_i]\leq\frac{C_*}{1+j-i}
 \qquad\text{for all } i_0\leq i<j\leq4i,
\end{equation}
and
\begin{equation}
\label{L1_end}
 \IP\big[M(T_{4i})>r_{2i}\mid\HH_{4i}\big]\geq c_*
 \qquad\text{for all } i\geq i_0.
\end{equation}
For $N=8^\ell$, $\ell\in\N$, let $d_N=\lceil2\ln N\rceil$, and let
$F_i\in\HH_i$, $N\leq i\leq2N$, be events such that, for some
$\beta\in(0,1)$ and all large enough~$\ell$, a.s.,
\begin{equation}
\label{L2}
 \IP[F_i\mid\HH_{i-d_N}]\geq(\ln N)^{-\beta}
 \qquad\text{for all } N\leq i\leq2N.
\end{equation}
Then, a.s., for infinitely many~$\ell$ there exists $i\in[N,2N]$,
$N=8^\ell$, such that~$F_i$ occurs and $M(T_i)>r_{i-1}$.
\end{theo}

\begin{proof}
We use the second moment method for the (weighted) number of
indices $i\in[N,2N]$ such that~$F_i$ occurs and~$X$ does not
return to~$r_{i-1}$ before reaching~$r_{4N}$. The weights~$\xi_i$
below (supported on~$F_i$) satisfy $\IE[\xi_i\mid\HH_{i-d_N}]=p$
exactly (whereas~\eqref{L2} only gives a lower bound on
$\IP[F_i\mid\HH_{i-d_N}]$, which does not control the joint
probabilities of two such events); this produces the factor~$p^2$
(and not only~$p$) in the contribution of pairs $i<j$ with
$j-i\geq2d_N$ to the second moment.

Let~$\ell$ be large, $N=8^\ell$, $d=d_N$, and $p=(\ln N)^{-\beta}$, and
denote by~$\IE_0$ and~$\IP_0$ the conditional expectation and
probability given~$\HH_{N-d}$. For $N\leq i\leq2N$ let
\[
 \xi_i=\frac{p\1{F_i}}{\IP[F_i\mid\HH_{i-d}]},\qquad
 \eta_i=\xi_i\1{T_{4N}<\tau_i},\qquad
 Z=\sum_{i=N}^{2N}\eta_i.
\]
By~\eqref{L2}, $\xi_i$ is $\HH_i$-measurable, $0\leq \xi_i\leq1$, and
$\IE[\xi_i\mid\HH_{i-d}]=p$. Since $4N\leq4i$, \eqref{L1} gives
\[
 \frac{c_*\,p}{3N+1}\leq
 \IE_0\eta_i=\IE_0\big[\xi_i\IP[T_{4N}<\tau_i\mid\HH_i]\big]
 \leq\frac{C_*\,p}{2N+1},
\]
so that $\IE_0Z\geq c_*p/3$. Next, let $N\leq i<j\leq2N$, and
$k=j-i$. Since $\{T_{4N}<\tau_i\}\subset\{T_j<\tau_i\}\in\HH_j$
and $\xi_j\leq1$, using~\eqref{L1} first at~$T_j$ and then at~$T_i$,
we obtain
\begin{align*}
 \IE_0[\eta_i\eta_j]&\leq
 \IE_0\big[\xi_i\1{T_j<\tau_i}\IP[T_{4N}<\tau_j\mid\HH_j]\big]\\
 &\leq\frac{C_*}{2N+1}\IE_0\big[\xi_i\IP[T_j<\tau_i\mid\HH_i]\big]
 \leq\frac{C_*^2\,p}{(2N+1)(1+k)}.
\end{align*}
If $k\geq2d$, then we use instead that
$\{T_{4N}<\tau_i\}\subset\{T_{j-d}<\tau_i\}$, that
$\xi_i\1{T_{j-d}<\tau_i}$ is $\HH_{j-d}$-measurable, that
$\IE[\xi_j\mid\HH_{j-d}]=p$, and that $j-d-i\geq k/2$; in this way,
we obtain
\begin{align*}
 \IE_0[\eta_i\eta_j]&\leq\frac{C_*}{2N+1}
  \IE_0\big[\xi_i\1{T_{j-d}<\tau_i}\xi_j\big]
 =\frac{C_*\,p}{2N+1}\IE_0\big[\xi_i\1{T_{j-d}<\tau_i}\big]\\
 &\leq\frac{C_*\,p}{2N+1}
  \IE_0\big[\xi_i\IP[T_{j-d}<\tau_i\mid\HH_i]\big]
 \leq\frac{2C_*^2\,p^2}{(2N+1)(1+k)}.
\end{align*}
Since also $\IE_0\eta_i^2\leq\IE_0\eta_i$, summing these bounds we obtain
\[
 \IE_0Z^2\leq C_*p+2C_*^2p\ln(1+2d)+4C_*^2p^2\ln(N+1).
\]
Since $\beta<1$, both~$p$ and $p\ln(1+2d)$ are $o(p^2\ln N)$ as
$\ell\to\infty$. So, by the (conditional) Paley--Zygmund inequality,
for some $c>0$ and all large enough~$\ell$,
\[
 \IP_0[Z>0]\geq\frac{(\IE_0Z)^2}{\IE_0Z^2}\geq\frac{c}{\ln N}.
\]
Denote $A_\ell=\{Z>0\}$; then $A_\ell\in\HH_{4N}$. Since
$4\cdot8^{\ell-1}=N/2\leq N-d$ for large~$\ell$, we have
$\IP[A_\ell\mid\HH_{4\cdot8^{\ell-1}}]\geq c/\ln N=c/(\ell\ln8)$, and
L\'evy's extension of the Borel--Cantelli lemma (see
e.g.\ Theorem~2.3.19 of~\cite{MPW16}) implies that, a.s., $A_\ell$
occurs for infinitely many~$\ell$.

Now, let $S_\ell=T_{4N}$ and $A'_\ell=\{M(T_{4N})>r_{2N}\}$, $N=8^\ell$.
Since $S_\ell\uparrow\infty$ and, by transience, the infimum
of~$X$ over $[S_\ell,\infty)$ is attained, $A'_\ell$ is the intersection
over $\ell'>\ell$ of the events $\{X_t>r_{2N}\text{ for all }t\in[S_\ell,S_{\ell'}]\}
\in\F_{S_{\ell'}}$; so, $A'_\ell\in\sigma\big(\bigcup_{\ell'}\F_{S_{\ell'}}\big)$. Also,
$\IP[A'_\ell\mid\F_{S_\ell}]\geq c_*$ by~\eqref{L1_end}. So, by
Lemma~\ref{l_Levy} (applied with ${\mathcal E}_\ell=\F_{S_\ell}$), a.s.,
$A_\ell\cap A'_\ell$ occurs for infinitely many~$\ell$. On $A_\ell\cap A'_\ell$, there exists $i\in[N,2N]$ such that
$\xi_i>0$ (that is, $F_i$ occurs) and $T_{4N}<\tau_i$, that is,
$X_t>r_{i-1}$ for all $t\in[T_i,T_{4N}]$; since also
$M(T_{4N})>r_{2N}\geq r_{i-1}$, we have $M(T_i)>r_{i-1}$.
\end{proof}

We use Theorem~\ref{t_lower_upper} in the following form.

\begin{cor}
\label{c_lower_upper}
Let $\delta>0$, and assume~\eqref{L1} and~\eqref{L1_end} with
$r_i=e^{\delta i}$. Assume also that, a.s.,
\begin{equation}
\label{early_clock}
 \lim_{\ell\to\infty}\Big(\ln\ln N\times\max_{N\leq i\leq2N}
 \frac{T_{i-d_N}}{r_i^2}\Big)=0, \qquad\text{where } N=8^\ell,
\end{equation}
and that, for some $\omega>0$, \eqref{L2} holds with
\[
 F_i=\Big\{T_i-T_{i-d_N}\leq\frac{\omega r_i^2}{\ln\ln N}\Big\},
 \qquad N\leq i\leq2N.
\]
Then, a.s.,
\[
 \limsup_{t\to\infty}\frac{M(t)}{\sqrt{t\ln_3t}}
 \geq\frac{e^{-\delta}}{\sqrt{\omega}}.
\]
\end{cor}

\begin{proof}
By Theorem~\ref{t_lower_upper}, a.s., for infinitely many~$\ell$
there exists $i\in[N,2N]$ such that~$F_i$ occurs and
$M(T_i)>r_{i-1}=e^{-\delta}r_i$. For such~$i$,
by~\eqref{early_clock}, we have
$T_i\leq(\omega+o(1))r_i^2/\ln\ln N$, where $o(1)\to0$ as
$\ell\to\infty$. In particular, $T_i\leq r_i^2=e^{2\delta i}$, so that
$\ln_3T_i\leq\ln\ln(2\delta i)\leq\ln\ln N+o(1)$; therefore,
$T_i\ln_3T_i\leq(\omega+o(1))r_i^2$. Since $T_i\to\infty$ as
$i\to\infty$, we obtain that, a.s.,
$M(t)/\sqrt{t\ln_3t}\geq(1+o(1))e^{-\delta}/\sqrt{\omega}$ for
arbitrarily large~$t$.
\end{proof}

\section{Examples}
\label{s_examples}
In this section we apply the above results to three classes of
``slightly transient'' processes: one-dimensional diffusions whose
drift involves iterated logarithms (Section~\ref{s_ex_diff}),
their discrete-time counterparts (Section~\ref{s_ex_Lamperti}),
and the norm of the two-dimensional simple random walk
conditioned on never hitting the origin, which turns out to be
a particular case of the latter (Section~\ref{s_ex_SRW}).
We first introduce some notation common to all the examples, and
reformulate the conclusions of Theorems~\ref{t_time}
and~\ref{t_upper} in this notation.

Let $e_1=1$ and $e_{k+1}=e^{e_k}$; on $(e_n,\infty)$ the
functions $\ln_0,\ldots,\ln_n$ are positive and increasing
(recall that $\ln_0x=x$). For $n\geq0$ let
$\Pi_n(x)=\ln_1x\cdots\ln_nx$ (with $\Pi_0\equiv1$), so that
$(\ln_kx)'=\big(x\Pi_{k-1}(x)\big)^{-1}$. For $n\geq 1$,
$a>1$, and $x>e_n$ let
\begin{equation}
\label{df_beta}
 \beta_{n,a}(x) = \sum_{k=0}^{n-1}\frac{1}{\Pi_k(x)}
  + \frac{a}{\Pi_n(x)}
\end{equation}
(so that $\beta_{1,a}(x)=1+a/\ln x$), and
\[
 b_{n,a}(x) = \frac{\beta_{n,a}(x)}{2x}, \qquad \theta = a-1.
\]
In all the examples below we take
\[
 \phi(x)=(\ln_nx)^{-\theta},
 \quad \text{ so that } \quad
 L_\phi(x) = \theta\ln_{n+1}x,
\]
for $x>e_n$ in the case of diffusions (then $x_*=e_n$), and for
$x\geq R_0$ in the discrete-time examples, where $R_0>e_n$ is fixed.
In the latter case the process may visit~$[0,R_0)$, and we
take $x_*=-\infty$ and extend~$\phi$ from~$[R_0,\infty)$ to
a positive continuous strictly decreasing function on~$\R$ (recall
that only the values of~$\phi$ at large arguments matter). In this
section, we abbreviate $L=L_\phi$.
Clearly, (LR) holds for~$\phi$ (recall that $n\geq 1$).
For a non-increasing function $G:\R_+\to(0,\infty)$,
setting $g(u)=G(u/\theta)^\theta$ we see that the event
of Theorem~\ref{t_time} becomes
\begin{equation}
\label{event_G}
 \big\{\!\ln_n M(t) \leq
 \ln_n t\times G(\ln_{n+1}t)
 \text{ for arbitrarily large }t\big\},
\end{equation}
and $\int^\infty g(u)\,du=\theta\int^\infty G(u)^\theta\,du$.
So, in the examples of Propositions~\ref{p_diffusion},
\ref{p_Lamperti}, and~\ref{p_SRW} the conclusion will be the
following:
\begin{equation}
\label{test_G}
\IP\big[\text{the event~\eqref{event_G} occurs}\big]
  = \begin{cases}
     0, & \text{if } \int^\infty G(u)^\theta\,du<\infty,\\
     1, & \text{if } \int^\infty G(u)^\theta\,du=\infty.
    \end{cases}
\end{equation}
In particular (cf.\ Corollary~\ref{c_limsup}), a.s.,
\begin{equation}
\label{limsup_G}
 \limsup_{t\to\infty}
 \frac{\ln_{n+1}t-\ln_{n+1}M(t)}{\ln_{n+2}t}
 = \frac{1}{\theta}.
\end{equation}
Also, in each of the examples below, (E) will hold with a
function~$\LL$ such that $\LL(x)\leq C\ln_{n+1}x$ for some~$C$ and
all large~$x$. Since then $\ln\LL(\sqrt{t})\leq\ln C+\ln_{n+2}t$,
Theorem~\ref{t_upper} will give that, for some constant~$A$, a.s.,
\begin{equation}
\label{upper_G}
 M(t)\leq\sqrt{A\,t\ln_{n+2}t}
 \qquad\text{for all large enough }t.
\end{equation}

Thus, in each of the examples below, it only remains to
verify~(H) and~(P) (to obtain~\eqref{test_G}
and~\eqref{limsup_G}) and~(E) and~(G) (to obtain~\eqref{upper_G});
recall that~(LR) holds by the choice of~$\phi$. For the diffusions
of Section~\ref{s_ex_diff}, we also obtain much more precise
information on the upper envelope of~$M$
(Proposition~\ref{p_diffusion_upper}).

\subsection{Slightly transient diffusions}
\label{s_ex_diff}
We start with one-dimensional diffusions whose drift involves
iterated logarithms, and which are transient but close to the
critical (recurrent) case. Let~$X$ be the solution of
\begin{equation}
\label{SDE}
 dX_t = b_{n,a}(X_t)\,dt + dW_t, \qquad X_0=x_0>e_n,
\end{equation}
where~$W$ is a standard Brownian motion. For $n=1$, $a=2$
this is the norm of the two-dimensional Brownian motion
conditioned on never hitting the unit disk~\cite{CC22}.
A direct computation shows that $\phi''/\phi'=-\beta_{n,a}(x)/x$,
that is, $\frac{1}{2}\phi''+b_{n,a}\phi'=0$; so, the function
$s=-\phi$ is a scale function for~$X$, with $s(\infty)=0$ and
$s(e_n+)=-\infty$. It is standard to obtain (cf.\
Proposition~5.5.22 of~\cite{KS91}; note also that~$X$ cannot
explode, since~$b_{n,a}$ is bounded on $[x',\infty)$ for any
$x'>e_n$) that~$X$ is well defined for all $t\geq 0$, stays
in~$(e_n,\infty)$, and is transient. We first control the clock of~$X$.

\begin{lem}
\label{l_diff_clock}
Let $x_1=x_0+1$ and $C_2=1+\beta_{n,a}(x_1)$. Then, for all
$\eps>0$, $T>0$, and $y>x_1$,
\[
 \IP\big[\bX_T\geq y\big]\leq\Big(1+\frac{1}{\eps}\Big)^{C_2/2}
 \exp\Big(-\frac{(y-x_1)^2}{2(1+\eps)T}\Big).
\]
Consequently, (G) holds with any $C_G<\frac{1}{2}$, and there exist
$c,C>0$ such that, a.s.,
\begin{equation}
\label{clock_diff}
 c\Big(\frac{t}{\ln\ln t}\Big)^{1/2}\leq\bX_t\leq
 C\,(t\ln\ln t)^{1/2}
 \qquad\text{for all large enough }t;
\end{equation}
in particular, (P) holds.
\end{lem}

\begin{proof}
Let $f(x)=((x-x_1)^+)^2$; since~$\beta_{n,a}$ is decreasing,
we have $\frac{1}{2}f''+b_{n,a}f'\leq C_2$, and also $(f')^2=4f$.
Fix $T>0$ and let $\alpha_s=\big(2(\eps T+s)\big)^{-1}$, so that
$\alpha_s'+2\alpha_s^2=0$. By the It\^o--Tanaka formula and the
occupation times formula (see~\cite[Chapter~VI]{RY99}), the process
\[
 Z_s=\exp\Big(\alpha_sf(X_s)-C_2\int_0^s\alpha_r\,dr\Big),
 \qquad s\in[0,T],
\]
is a positive local supermartingale, hence a supermartingale. Since
$Z_0=1$, $\alpha$ is decreasing, $\alpha_T=\big(2(1+\eps)T\big)^{-1}$,
and $\int_0^T\alpha_r\,dr=\frac{1}{2}\ln(1+\eps^{-1})$, the
optional stopping theorem at time $\sigma_y\wedge T$ gives
\[
 \IP[\sigma_y\leq T]\exp\Big(\frac{(y-x_1)^2}{2(1+\eps)T}
 -\frac{C_2}{2}\ln\Big(1+\frac{1}{\eps}\Big)\Big)
 \leq\IE Z_{\sigma_y\wedge T}\leq1,
\]
which implies the first claim, since $\{\bX_T\geq y\}=\{\sigma_y\leq T\}$.

Now, let $\eps\in(0,1)$. Since
$(x-x_1)^2\geq(1-\eps)x^2-\eps^{-1}x_1^2$, the first claim implies that
$\IP[X_t\geq x]\leq C_\eps
\exp\big(-\frac{(1-\eps)x^2}{2(1+\eps)t}\big)$ for all $t\geq1$ and
$x\geq0$; so, (G) holds with any $C_G<\frac{1}{2}$. Next, let
$t_k=2^k$. By the first claim with $\eps=1$ and
$y=C(t_k\ln\ln t_k)^{1/2}$, we
have $\IP[\bX_{t_k}\geq y]\leq C'(\ln t_k)^{-C^2/5}$ for large~$k$,
which is summable in~$k$ if $C^2>5$; by the Borel--Cantelli lemma
and the monotonicity of~$\bX$, this implies the upper bound
in~\eqref{clock_diff} (with another constant~$C$). Finally, by
It\^o's formula, 
\[
X_t^2-t=X_0^2+\int_0^t\beta_{n,a}(X_s)\,ds
+2\int_0^tX_s\,dW_s
\]
is a local submartingale, so the lower bound
in~\eqref{clock_diff} follows from Lemma~\ref{l_Lyapunov_P} (applied
with $f(x)=x^2$, $q=2$, $\nu=1$, and with~$0$ in place of~$x_0$,
so that $\rho_s=\infty$).
\end{proof}

\begin{prop}
\label{p_diffusion}
For the process~\eqref{SDE} with $n\geq 1$ and $a>1$,
\eqref{test_G} and~\eqref{limsup_G} hold. Also,
the conclusions of Theorem~\ref{t_cont} and
Corollary~\ref{c_gap} hold, with
$D_t=\theta\big(\ln_{n+1}\bX_t-\ln_{n+1}M(t)\big)$.
\end{prop}

\begin{proof}
By It\^o's formula, $\phi(X)$ is a local martingale, so
Theorem~\ref{t_cont} applies; in particular, (H) holds. Also, (P)
holds by Lemma~\ref{l_diff_clock}, and~(LR) holds since $n\geq1$.
\end{proof}

For $n=1$, $a=2$, \eqref{test_G} is Theorem~1.1 of~\cite{CC22},
where it is additionally assumed that $t\mapsto \ln t\times
G(\ln\ln t)$ is non-decreasing (this assumption can be removed by an
elementary argument, using the function
$u\mapsto e^{-u}\sup_{0\leq v\leq u}e^vG(v)$ and the monotonicity
of~$M$).

Now, we turn to the upper envelope of~$M$.

\begin{prop}
\label{p_diffusion_upper}
For the process~\eqref{SDE} with $n\geq1$ and $a>1$,
\eqref{upper_G} holds.
\begin{itemize}
 \item[(i)] If $n=1$, then, a.s.,
\[
 \limsup_{t\to\infty}\frac{M(t)}{\sqrt{t\ln_3t}}=\sqrt{2}.
\]
 \item[(ii)] If $n\geq2$, then, for any non-increasing function
 $h:\R_+\to(0,1)$, the probability of the event
\[
 \big\{L(\sqrt{t})-L\big(M(t)\big)\leq h\big(L(\sqrt{t})\big)
  \text{ for arbitrarily large }t\big\}
\]
(recall that $L(x)=\theta\ln_{n+1}x$) equals~$0$ if
$\int^\infty du/\ln(1/h(u))<\infty$, and equals~$1$ if
$\int^\infty du/\ln(1/h(u))=\infty$. In particular, abbreviating
$\Gamma_t=\ln_{n-1}\sqrt{t}-\ln_{n-1}M(t)$, for any $\eps>0$
and $K>0$, a.s.,
\begin{equation}
\label{ln_n-2}
\begin{aligned}
 &\Gamma_t\geq(\ln_{n-1}\sqrt{t})^{1-\eps}
 &&\text{for all large enough }t,\\
 &\Gamma_t\leq\frac{\ln_{n-1}\sqrt{t}}{(\ln_n\sqrt{t})^K}
 &&\text{for arbitrarily large }t.
\end{aligned}
\end{equation}
So, if $n=2$, then, a.s.,
$M(t)\leq\sqrt{t}\exp\big(-(\ln t)^{1-\eps}\big)$ for all large
enough~$t$, but
$M(t)\geq\sqrt{t}\exp\big(-\ln t/(\ln\ln t)^K\big)$ for
arbitrarily large~$t$; if $n\geq3$, then, a.s.,
$\frac{\ln M(t)}{\ln t}\to0$.
\end{itemize}
\end{prop}

\begin{proof}
By Lemma~\ref{l_Lyapunov_E} (see the discussion after it), (E)
holds with $\LL=L$ and $B=0$. By Lemma~\ref{l_diff_clock}, (G)
holds with any $C_G<\frac{1}{2}$. So, Theorem~\ref{t_upper}
implies~\eqref{upper_G}; moreover, if $n=1$, then
$\ln L(\sqrt{t})=\ln\theta+\ln_3\sqrt{t}=\ln_3t+O(1)$, and so,
a.s., $\limsup_{t\to\infty}M(t)/\sqrt{t\ln_3t}\leq\sqrt{2}$.

(i) Let $n=1$; it remains to prove the lower bound. Fix
$\delta\in(0,1]$ and $\omega>\frac{1}{2}$; we check the assumptions
of Corollary~\ref{c_lower_upper} with $r_i=e^{\delta i}$ (so that
$T_i=\sigma_{r_i}$). Let $i\geq\max\{2,\delta^{-1}\ln x_0+1\}$ and
$j>i$. Since $\phi(X)$ is a local martingale, $X_{T_i}=r_i$, and
$\phi(r_k)=(\delta k)^{-\theta}$, the optional stopping theorem
gives (as in the proof of Theorem~\ref{t_cont})
\[
 \IP[T_j<\tau_i\mid\HH_i]
 =\frac{(i-1)^{-\theta}-i^{-\theta}}{(i-1)^{-\theta}-j^{-\theta}}.
\]
Since $u^{-\theta-1}\asymp i^{-\theta-1}$ uniformly in
$u\in[i-1,4i]$, by the mean value theorem, for $j\leq4i$ the
numerator and the denominator are of order $i^{-\theta-1}$ and
$(1+j-i)\,i^{-\theta-1}$, respectively; this implies~\eqref{L1}. Next, since $M(T_{4i})=m(r_{4i})$, by~(H) with
$K=1$ (see Theorem~\ref{t_cont}) we have
\[
 \IP\big[M(T_{4i})>r_{2i}\mid\HH_{4i}\big]
 =1-\frac{\phi(r_{4i})}{\phi(r_{2i})}=1-2^{-\theta},
\]
which gives~\eqref{L1_end}. Next, the lower bound
in~\eqref{clock_diff} (applied with $t=C'r_i^2\ln i$, where~$C'$ is
large enough) implies that, a.s., $T_i\leq C'r_i^2\ln i$ for all
large enough~$i$. Since
$r_{i-d_N}^2\leq r_i^2N^{-4\delta}$, this
implies~\eqref{early_clock}. Finally, let $N=8^\ell$, $d=d_N$,
$N\leq i\leq 2N$, and $s=\omega r_i^2/\ln\ln N$. Since $b_{1,a}>0$, we
have $X_{T_{i-d}+s}-X_{T_{i-d}}\geq W_{T_{i-d}+s}-W_{T_{i-d}}$; so,
by the strong Markov property of~$W$, with~$\xi$ a standard Gaussian
random variable,
\[
 \IP\big[T_i-T_{i-d}\leq s\mid\HH_{i-d}\big]\geq
 \IP\big[\sqrt{s}\,\xi\geq r_i\big]
 =\IP\Big[\xi\geq\Big(\frac{\ln\ln N}{\omega}\Big)^{1/2}\Big]
 =(\ln N)^{-\frac{1}{2\omega}+o(1)}
\]
as $\ell\to\infty$, uniformly in~$i$. Since
$\omega>\frac{1}{2}$, \eqref{L2} holds with any
$\beta\in\big(\frac{1}{2\omega},1\big)$ and the events~$F_i$ of
Corollary~\ref{c_lower_upper}. So, by
Corollary~\ref{c_lower_upper}, the limsup in~(i) is a.s.\ at least
$e^{-\delta}/\sqrt{\omega}$.
Since $\delta\in(0,1]$ and $\omega>\frac{1}{2}$ are arbitrary, this
proves~(i).

(ii) Let $n\geq2$. We check~(A) with $\chi(t)=\sqrt{t}$ and
$\zeta(u)=\exp(-e^{u/(2\theta)})$; clearly,
$\int^\infty du/\ln(1/\zeta(u))<\infty$. By~\eqref{clock_diff},
a.s., for all large~$t$ we have
$\sqrt{t}/\ln t\leq\bX_t\leq\sqrt{t}\ln t$, and then, since
$zL'(z)=\theta/\Pi_n(z)\leq\theta/\ln z$ is non-increasing,
\[
 \big|L(\bX_t)-L(\sqrt{t})\big|\leq
 \ln\ln t\times\frac{\theta}{\ln(\sqrt{t}/\ln t)}
 \leq\frac{3\theta\ln\ln t}{\ln t}.
\]
On the other hand, since $n\geq2$,
$\zeta(L(\sqrt{t}))=\exp\big(-(\ln_n\sqrt{t})^{1/2}\big)
\geq\exp\big(-(\ln_2t)^{1/2}\big)$, which is larger than
$3\theta\ln\ln t/\ln t$ for large~$t$. So, (A) holds, and the
integral test follows from Theorem~\ref{t_upper_cont}.

To prove~\eqref{ln_n-2}, abbreviate $A_t=\ln_{n-1}\sqrt{t}$,
$B_t=\ln A_t=\ln_n\sqrt{t}$, and $J_t=L(\sqrt{t})-L(M(t))$. Since
$L(\sqrt{t})=\theta\ln B_t$ and $L(M(t))=\theta\ln\ln_nM(t)$, we have
$\ln_nM(t)=B_te^{-J_t/\theta}$, and therefore, for all large
enough~$t$,
\[
 \frac{\Gamma_t}{A_t}=1-\exp\big(-B_t(1-e^{-J_t/\theta})\big).
\]
Using twice the inequalities
$(1-e^{-1})\min\{1,z\}\leq1-e^{-z}\leq\min\{1,z\}$, $z\geq0$, we
obtain that there exist $c,C>0$ (depending on~$\theta$) such that,
if $J_t\geq0$ and $B_t\geq1$, then
\[
 c\min\{1,B_tJ_t\}\leq\frac{\Gamma_t}{A_t}\leq C\min\{1,B_tJ_t\}.
\]
We use the above integral test with
$h_1(u)=\exp(-\eps e^{u/\theta})$ and
$h_2(u)=\frac{1}{2}e^{-(K+2)u/\theta}$, which are non-increasing;
the integral converges for~$h_1$ and diverges for~$h_2$. Since $e^{L(\sqrt{t})/\theta}=B_t$,
we have $h_1(L(\sqrt{t}))=A_t^{-\eps}$ and
$h_2(L(\sqrt{t}))=\frac{1}{2}B_t^{-K-2}$. So, by the convergent part
of the test, a.s., for all large enough~$t$ we have
$J_t>A_t^{-\eps}$, and then
$\Gamma_t/A_t\geq cB_tA_t^{-\eps}\geq A_t^{-\eps}$ (recall that
$B_t\to\infty$ and $B_tA_t^{-\eps}\to0$). By the divergent part of
the test, a.s., for arbitrarily large~$t$ we have
$0<J_t\leq\frac{1}{2}B_t^{-K-2}$, and then
$\Gamma_t/A_t\leq\frac{C}{2}B_t^{-K-1}\leq B_t^{-K}$. This
proves~\eqref{ln_n-2}.

For $n=2$, we have $\Gamma_t=\ln\big(\sqrt{t}/M(t)\big)$,
and~\eqref{ln_n-2} gives the claims about~$M$ (with slightly
different~$\eps$ and~$K$). If $n\geq3$, then~\eqref{ln_n-2} implies
that $\Gamma_t\to\infty$, that is,
$\ln_{n-2}M(t)=o(\ln_{n-2}\sqrt{t})$; for $n=3$,
this means that $\ln M(t)/\ln t\to0$. If $n\geq4$, then, for any
$\gamma\in(0,1)$, we have $\ln_{n-2}(z^\gamma)/\ln_{n-2}z\to1$ as
$z\to\infty$, and so, a.s., $M(t)<t^{\gamma/2}$ for all large
enough~$t$; that is, $\ln M(t)/\ln t\to0$ in this case too.
\end{proof}

For $n=1$ and $a=2$, Theorem~1.2 of~\cite{CC22} states that the
limsup in Proposition~\ref{p_diffusion_upper}~(i) is a.s.\ a positive
finite constant, whose value was not known;
Proposition~\ref{p_diffusion_upper}~(i) shows that it
equals~$\sqrt{2}$ (for any $a>1$). For $n\geq2$,
\eqref{upper_G} is far from optimal. The reason is that, for
$n\geq2$, the fluctuations of~$\bX_t$ around~$\sqrt{t}$
(by~\eqref{clock_diff}, $|\ln\bX_t-\frac{1}{2}\ln t|=O(\ln_3t)$
a.s.) are not seen by the
test of Theorem~\ref{t_cont}~(ii), and so the upper envelope
of~$M$ is governed by the (rare) small gaps between~$\bX$ and~$M$;
for $n=1$, these fluctuations are seen by the test, and the upper
envelope of~$M$ is determined by the joint behaviour of the gaps
and of the clock (in particular, for $n=1$, (A) cannot hold with
$\chi(t)=\sqrt{t}$: otherwise, the proof of
Theorem~\ref{t_upper_cont} would give $M(t)<\sqrt{t}$ for all large
enough~$t$, which contradicts~(i)). Note also that, for $n\geq2$
and $r_i=e^{\delta i}$, the probability
$1-\phi(r_{4i})/\phi(r_{2i})$ of never returning below~$r_{2i}$
after time~$T_{4i}$ goes to~$0$ as $i\to\infty$, so
that~\eqref{L1_end} fails.

\subsection{Slightly transient Lamperti-type processes}
\label{s_ex_Lamperti}
Now, we consider the discrete-time counterparts of~\eqref{SDE}:
processes with asymptotically zero drift, for which the ratio of
the drift to the second moment of the jumps involves iterated
logarithms.
Let $\TT=\Z_+$ and $\Delta_t=X_{t+1}-X_t$. Fix $n\geq 1$ and
$a>1$, and assume the following:
\begin{itemize}
 \item[\textbf{(D)}] There exist $B<\infty$, $\nu>0$, $C_0\geq0$,
 and $x_0>e_n$ such that $|\Delta_t|\leq B$ a.s.\ for all~$t$, and,
 on $\{X_t\geq x_0\}$,
 \begin{align*}
  \IE[\Delta_t^2\mid\F_t] &\geq \nu, \\
  \Big| 2X_t\IE[\Delta_t\mid\F_t]
  - \beta_{n,a}(X_t)\IE[\Delta_t^2\mid\F_t]\Big| &\leq
   \frac{C_0}{\Pi_n(X_t)\ln_nX_t}.
 \end{align*}
 Also, $\limsup_{t\to\infty}X_t=\infty$ a.s.
\end{itemize}
Observe that~$X$ is not assumed to be a Markov process. Also, the
last condition in~(D) (which is the non-confinement
condition~(L2) of~\cite[Section~3.3]{MPW16}) does not follow from the
other ones, since these impose no condition on the drift or on the
second moment of the jumps on $\{X_t<x_0\}$.
In the case of a time-homogeneous Markov chain, with
$\mu_k(x)=\IE[\Delta_t^k\mid X_t=x]$,
the drift condition in~(D) means that (recall~\eqref{df_beta})
\[
 \frac{2x\mu_1(x)}{\mu_2(x)} = \beta_{n,a}(x)
 + O\Big(\frac{1}{\Pi_n(x)\ln_nx}\Big).
\]
For Markov chains, the recurrence/transience classification in
this setting is due to Menshikov, Asymont, and
Iasnogorodski~\cite{MAI95}: under suitable moment conditions,
the chain is transient if $a>1$ and recurrent if $a<1$
(see Theorem~4 of~\cite{MAI95} as quoted in Section~7.4
of~\cite{MPW16}, where chains of this type are called
\emph{$n$-critically transient}; see also
Corollaries~2.12 and~2.17 of~\cite{DKW25}). Without the Markov
property, the transience of~$X$ under~(D) is a part of
Proposition~\ref{p_Lamperti} below.
The simplest example is the nearest-neighbour random walk
on~$\Z_+$ with
\begin{equation}
\label{df_nn_walk}
 \IP[X_{t+1}=x+1\mid X_t=x] = 1- \IP[X_{t+1}=x-1\mid X_t=x]
  = \frac{1}{2}\big(1+b_{n,a}(x)\big)
\end{equation}
for all large enough~$x$ (the transition probabilities for
the other~$x$'s are arbitrary, provided the walk is irreducible);
it satisfies~(D) with $C_0=0$. Another example will be considered
in Section~\ref{s_ex_SRW}.

Since~(D) remains valid under the conditional probability
$\IP[\,\cdot\mid X_0\leq C]$ for any constant~$C$ such that
$\IP[X_0\leq C]>0$, and all our claims are almost sure ones, we
assume from now on that~$X_0$ is a.s.\ bounded by a constant (as
required in Lemma~\ref{l_Gauss}). This is legitimate: the constants
in~(H) obtained below and the constant~$C_G$ provided by
Lemma~\ref{l_Gauss} (hence also the constant~$A$
in~\eqref{upper_G}) do not depend on this bound, and, since
$\{X_0\leq C\}\in\F_0\subset\F_{\sigma_y}$, conditioning on this
event does not change the conditional probabilities in~(H) on it.
Let us fix~$t$, abbreviate $x=X_t$ and
$\mu_k=\IE[\Delta_t^k\mid\F_t]$, $k=1,2$ (in the Markovian case,
$\mu_k=\mu_k(x)$), and, on
$\{x\geq x_0\}$, let
$\vartheta_t=\Pi_n(x)\big(2x\mu_1-\beta_{n,a}(x)\mu_2\big)/\mu_2$;
under~(D), we have $|\vartheta_t|\leq C_0/(\nu\ln_nx)$. For $r>0$
and $x_1\geq x_0$, let $\psi_r(x)=(\ln_nx)^{-r}$ for $x\geq x_1$
and $\psi_r(x)=\psi_r(x_1)$ for $x<x_1$. On $(x_1,\infty)$, the
function $w_r=-\psi_r'$ satisfies $w_r'/w_r=-\beta_{n,r+1}(x)/x$
and $|w_r''(z)|\leq Cz^{-2}w_r(z)$. Therefore, Taylor's formula
and the boundedness of the jumps give, on $\{X_t\geq x_1+B\}$,
\begin{align}
 \IE\big[\psi_r(X_{t+1})-\psi_r(X_t)\mid\F_t\big]
 &= -w_r(x)\mu_1-\frac{1}{2}w_r'(x)\mu_2
   +O\big(x^{-2}w_r(x)\big)\nonumber\\
 &= \frac{w_r(x)\mu_2}{2x\Pi_n(x)}
 \Big(r-\theta-\vartheta_t+O\Big(\frac{\Pi_n(x)}{x}\Big)\Big),
\label{Taylor_r}
\end{align}
where we also used that
$\beta_{n,r+1}-\beta_{n,a}=(r-\theta)/\Pi_n$ and $\mu_2\geq\nu$;
the constants in the $O$'s do not depend on~$t$. Also, since
$\beta_{n,a}\geq1$, on $\{X_t\geq x_0\}$ we have
\[
 \IE[X_{t+1}^2-X_t^2\mid\F_t]=2x\mu_1+\mu_2
 =\mu_2\big(1+\beta_{n,a}(x)\big)+\frac{\mu_2\vartheta_t}{\Pi_n(x)},
\]
which is at least~$\nu$ for large~$x$, and is bounded from above;
also, on $\{X_t<x_0\}$, it is at most $2x_0B+B^2$. Since
$\bX_t\leq X_0+Bt$, Lemma~\ref{l_Lyapunov_P} (with
$f(x)=x^2$) shows that~(P) holds as soon as~$X$ is transient,
and Lemma~\ref{l_Gauss} shows that~(G) holds.

\begin{prop}
\label{p_Lamperti}
Assume~(D). Then~$X$ is transient, and~(H) and~(P) hold.
Consequently, \eqref{test_G}, \eqref{limsup_G},
and~\eqref{upper_G} hold.
\end{prop}

\begin{proof}
For $\gamma>0$ let $\psi_\pm=\psi_\theta\mp\gamma\psi_{\theta+1}$.
Since $w_{\theta+1}(x)=(\theta+1)w_\theta(x)/(\theta\ln_nx)$,
by~\eqref{Taylor_r} we have, on $\{X_t\geq x_1+B\}$,
\[
 \IE\big[\psi_\pm(X_{t+1})-\psi_\pm(X_t)\mid\F_t\big]
 = \frac{w_\theta(x)\mu_2}{2x\Pi_n(x)}
 \Big(-\vartheta_t\mp\frac{\gamma(\theta+1)}{\theta\ln_nx}
  +O\big((\ln_nx)^{-2}\big)\Big).
\]
Choosing~$\gamma$ so large that $\gamma(\theta+1)/\theta>C_0/\nu$,
and then~$x_1$ large enough, we obtain that~\eqref{drift_phi_pm}
holds on $\{X_t\geq x_1+B\}$. Also, if~$x_1$ is large enough,
then~$\psi_\pm$ are non-increasing, and
$\frac{1}{2}\phi\leq\psi_\pm\leq2\phi$ on $[x_1,\infty)$. By
Lemma~\ref{l_Lyapunov_H}~(i) (with $x_1+B$ in place of~$x_0$),
for $v\geq x_1+B$ and $y>v$ we have
$\IP[\liminf_{t\to\infty}X_t<v]\leq\IP[\tau_{y,v}<\infty]\leq
\psi_+(y)/\psi_+(v)$, which goes to~$0$ as $y\to\infty$ (note
that the proof of Lemma~\ref{l_Lyapunov_H}~(i) does not use the
transience of~$X$, but only that $\sigma_y<\infty$, which holds
since $\limsup_{t\to\infty}X_t=\infty$). So, $X$ is transient,
and hence~(P) holds. Then, since the jumps are bounded and
$\phi(v-B)/\phi(v)\to1$ as $v\to\infty$, we have
$\psi_-(X_{\tau_{y,v}})\leq\psi_-(v-B)\leq 8\psi_-(v)$ for large~$v$,
and Lemma~\ref{l_Lyapunov_H} gives~(H). Theorem~\ref{t_time} and
Corollary~\ref{c_limsup} now imply~\eqref{test_G}
and~\eqref{limsup_G}.

Finally, since $|\vartheta_t|\leq C_0/(\nu\ln_nX_t)$,
\eqref{Taylor_r} (with $r=\theta+1$) shows that, enlarging~$x_1$ if
necessary, we have
$\IE[\psi_{\theta+1}(X_{t+1})-\psi_{\theta+1}(X_t)\mid\F_t]\geq0$
on $\{X_t\geq x_1+B\}$. By Lemma~\ref{l_Lyapunov_E} (applied with
$\psi=\psi_{\theta+1}$ and with $x_1+B$ in place of~$x_0$),
(E) holds with $\LL(x)=(\theta+1)\ln_{n+1}x$ on $[x_1,\infty)$.
Since also~(G) holds (see the discussion before the proposition),
\eqref{upper_G} follows from Theorem~\ref{t_upper}.
\end{proof}

\begin{rem}
\label{r_Lamperti}
Assume that, in~(D), the error term is only known to be at most
$f(X_t)/\Pi_n(X_t)$, where~$f$ is a (deterministic) function such
that $f(x)\to0$ as $x\to\infty$. Then, the above construction need
no longer provide Lyapunov functions comparable to~$\phi$. Still,
then $|\vartheta_t|\leq f(X_t)/\nu$, and so, by~\eqref{Taylor_r},
for any $\eta\in(0,\theta)$, \eqref{drift_phi_pm} holds on
$\{X_t\geq x_1+B\}$ with $\psi_+=\psi_{\theta-\eta}$ and
$\psi_-=\psi_{\theta+\eta}$, if~$x_1$ is large enough. As in the
proof of Proposition~\ref{p_Lamperti}, this implies that~$X$ is
transient and~(P) holds, and (see the discussion after the proof
of Lemma~\ref{l_Lyapunov_H}) that~(H${}^+$) and~(H${}^-$) hold with
$\phi_\pm(x)=(\ln_nx)^{-(\theta\mp\eta)}$; note that
$\phi_+/\phi_-$ is unbounded. Theorem~\ref{t_onesided} then gives
one-sided versions of~\eqref{test_G}: the event~\eqref{event_G}
has probability~$0$ if $\int^\infty G(u)^{\theta-\eta}\,du<\infty$,
and probability~$1$ if $\int^\infty G(u)^{\theta+\eta}\,du=\infty$.
Also, since~$\eta$ is arbitrary, the limsup claims of
Theorem~\ref{t_onesided} imply that~\eqref{limsup_G} still holds,
and~\eqref{upper_G} still holds with the same proof.
\end{rem}

\subsection{Conditioned two-dimensional simple random walk}
\label{s_ex_SRW}
Let~$\mathfrak a(\cdot)$ be the potential kernel of the simple random
walk on~$\Z^2$; recall that $\mathfrak a(0)=0$, $\mathfrak a$ is harmonic
outside the origin, and
\begin{equation}
\label{formula_for_a}
 \mathfrak a(x) = \frac{2}{\pi}\ln\|x\| + \gamma' + O(\|x\|^{-2})
\end{equation}
as $x\to\infty$ \cite[Theorem~4.4.4]{LL10}. Let~$\s$ be
the Doob $h$-transform of the simple random walk with
respect to~$\mathfrak a$, i.e., the Markov chain on~$\Z^2\setminus\{0\}$
which jumps from~$x$ to its neighbour~$y$ with
probability~$\frac{\mathfrak a(y)}{4\mathfrak a(x)}$, started from a fixed site;
see~\cite{CP23,CPV16,PRU20}.
Let $X_t=\|\s_t\|$ and $\F_t=\sigma(\s_0,\ldots,\s_t)$, so that
$M(t)=\min_{s\geq t}\|\s_s\|$.
It turns out that~$X$ is a particular case of the processes of
Section~\ref{s_ex_Lamperti}:

\begin{prop}
\label{p_SRW}
The process~$X$ satisfies~(D) with $n=1$ and $a=2$. Consequently,
for any non-increasing function $G:\R_+\to(0,\infty)$,
\[
 \IP\big[\ln M(t)\leq \ln t\times G(\ln_2t)
  \text{ for arbitrarily large }t\big]
  = \begin{cases}
     0, & \text{if } \int^\infty G(u)\,du<\infty,\\
     1, & \text{if } \int^\infty G(u)\,du=\infty,
    \end{cases}
\]
and, a.s.,
\[
 \limsup_{t\to\infty}\frac{M(t)}{\sqrt{t\ln_3t}}<\infty.
\]
\end{prop}

\begin{proof}
The walk~$\s$ is transient~\cite{CPV16}, so
$\limsup_{t\to\infty}X_t=\infty$, and the jumps of~$X$ are bounded
by~$1$. Let $x=(x^{(1)},x^{(2)})\in\Z^2\setminus\{0\}$, $r=\|x\|$, and let
$\mu_k=\IE\big[(X_{t+1}-r)^k\mid\s_t=x\big]$, $k=1,2$. Let
$\mathbf{e}_1,\mathbf{e}_2$ be the coordinate unit vectors. Since
$\|x\pm\mathbf{e}_i\|-r=\pm x^{(i)}/r+O(r^{-1})$ and,
by~\eqref{formula_for_a},
$\mathfrak a(x\pm\mathbf{e}_i)/(4\mathfrak a(x))=\frac{1}{4}+O((r\ln r)^{-1})$, we have
\[
 \mu_2=\frac{1}{4}\sum_{i=1}^2\frac{2(x^{(i)})^2}{r^2}+O(r^{-1})
 =\frac{1}{2}+O(r^{-1}).
\]
Next, the harmonicity of~$\mathfrak a$ and~\eqref{formula_for_a} give
\begin{align*}
 2r\mu_1+\mu_2&=\IE\big[X_{t+1}^2-X_t^2\mid \s_t=x\big]
 = 1+\frac{1}{2\mathfrak a(x)}\sum_{i=1}^2
    x^{(i)}\big(\mathfrak a(x+\mathbf{e}_i)-\mathfrak a(x-\mathbf{e}_i)\big)\\
 &= 1+\frac{\frac{2}{\pi}+O(r^{-1})}{\mathfrak a(x)},
\end{align*}
which equals $1+\frac{1}{\ln r}+O\big(\frac{1}{\ln^2r}\big)$, again
by~\eqref{formula_for_a}. Therefore,
\[
 2r\mu_1-\Big(1+\frac{2}{\ln r}\Big)\mu_2
 =\Big(1+\frac{1}{\ln r}\Big)(1-2\mu_2)
  +O\Big(\frac{1}{\ln^2r}\Big)=O\Big(\frac{1}{\ln^2r}\Big),
\]
and so~(D) holds with $n=1$, $a=2$ (note that
$\beta_{1,2}(r)=1+2/\ln r$ and $\Pi_1(r)\ln_1r=\ln^2r$), $B=1$,
and $\nu=\frac{1}{4}$. Since $\theta=1$, the claims follow
from Proposition~\ref{p_Lamperti}
(see~\eqref{event_G}--\eqref{upper_G}).
\end{proof}

Proposition~\ref{p_SRW} is the discrete counterpart of
Theorem~1.1 of~\cite{CC22}. The same dichotomy is contained in
Theorem~1 of~\cite{CP23} (under the same additional monotonicity
assumption as in~\cite{CC22}); there, it was
derived from the results of~\cite{CC22} by means of a coupling
of~$\s$ with the conditioned two-dimensional Brownian motion.
Theorem~1 of~\cite{CP23} also shows that
$\limsup_{t\to\infty}M(t)/\sqrt{t\ln_3t}$
is a.s.\ a positive finite constant; the second claim of
Proposition~\ref{p_SRW} gives a direct proof of the fact that
this limsup is finite. The proof of Proposition~\ref{p_SRW} uses
neither such a coupling nor the renewal structure of~\cite{CC22}.
On the other hand, Proposition~\ref{p_diffusion_upper}~(i) and the
coupling of~\cite{CP23} identify the value of this constant:

\begin{cor}
\label{c_SRW}
Almost surely,
\[
 \limsup_{t\to\infty}\frac{M(t)}{\sqrt{t\ln_3t}}=1.
\]
\end{cor}

\begin{proof}
By Theorem~4 and~(9) of~\cite{CP23}, for any $\eps>0$, the walk~$\s$
(linearly interpolated in time) can be coupled, with probability at
least $1-\eps$, with a planar Brownian motion~$\widehat W$ with
covariance matrix $\frac{1}{2}I$ conditioned on never hitting a
disk of some radius~$\rho_0>0$, in such a way that
$\|\s_t\|/\|\widehat W_t\|\to1$ as $t\to\infty$. By scaling, the
process~$R$ defined by $\|\widehat W_t\|=\rho_0R_{t/(2\rho_0^2)}$
is a solution of~\eqref{SDE} with $n=1$, $a=2$ (with some Brownian
motion and a suitable initial point), so that, by Proposition~\ref{p_diffusion_upper}~(i),
$\limsup_{t\to\infty}\inf_{s\geq t}\|\widehat W_s\|/\sqrt{t\ln_3t}=1$
a.s. Since the ratio of the norms goes to~$1$, the same holds for
the ratio of the future minima, and the interpolation changes the
future minimum by at most~$1$; since~$\eps$ is arbitrary, the claim
follows.
\end{proof}

\section*{Acknowledgements}
This paper was written with substantial assistance
from several large language models. 
The author has verified all the proofs and takes full
responsibility for the content of the paper.

The author was partially supported by
CMUP, member of LASI, which is financed by national funds
through FCT --- Funda\c{c}\~ao
para a Ci\^encia e a Tecnologia, I.P.,
under the project with reference UID/00144/2025,
\url{https://doi.org/10.54499/UID/00144/2025}.

\end{document}